\documentclass[reqno]{amsart}
\usepackage{amssymb}
\usepackage{hyperref}
\usepackage[capitalise]{cleveref}
\usepackage{thmtools}
\allowdisplaybreaks
\newtheorem{thm}{Theorem}[section]
\newtheorem{unthm}{Theorem}

\makeatletter
\newcommand{\neutralize}[1]{\expandafter\let\csname c@#1\endcsname\count@}
\makeatother
\newenvironment{thmp}[1]
    {\renewcommand{\thethm}{\ref*{#1}$'$}
        \neutralize{thm}\phantomsection
        \begin{thm}}
    {\end{thm}}
\newtheorem{prop}[thm]{Proposition}
\newtheorem{lem}[thm]{Lemma}
\newtheorem{cor}[thm]{Corollary}
\theoremstyle{definition}

\newtheorem*{undefn}{Definition}
\newtheorem{nota}[thm]{Notation}
\newtheorem{rem}[thm]{Remark}

\newcommand{\bC}{\mathbb{C}}
\newcommand{\bE}{\mathbb{E}}
\newcommand{\bH}{\mathbb{H}}
\newcommand{\bR}{\mathbb{R}}
\newcommand{\bY}{\mathbb{Y}}
\newcommand{\bZ}{\mathbb{Z}}

\newcommand{\bfi}{\mathbf{i}}
\newcommand{\bfj}{\mathbf{j}}
\newcommand{\bfp}{\mathbf{p}}
\newcommand{\bfq}{\mathbf{q}}
\newcommand{\bfr}{\mathbf{r}}

\newcommand{\bfz}{\mathbf{z}}
\newcommand{\bfone}{\mathbf{1}}

\newcommand{\cD}{\mathcal{D}}
\newcommand{\cM}{\mathcal{M}}

\newcommand{\cP}{\mathcal{P}}
\newcommand{\cS}{\mathcal{S}}
\newcommand{\cT}{\mathcal{T}}
\newcommand{\cU}{\mathcal{U}}

\newcommand{\HS}{\mathrm{HS}}
\newcommand{\Ind}{\mathrm{Ind}}
\newcommand{\Orb}{\mathrm{Orb}}
\newcommand{\Per}{\mathrm{Per}}
\newcommand{\Res}{\mathrm{Res}}
\newcommand{\SST}{\mathrm{SST}}
\newcommand{\Sym}{\mathrm{Sym}}
\newcommand{\Tr}{\mathrm{Tr}}
\newcommand{\Wg}{\mathrm{Wg}}
\newcommand{\diag}{\mathrm{diag}}
\newcommand{\op}{\mathrm{op}}
\newcommand{\sgn}{\mathrm{sgn}}
\newcommand{\tr}{\mathrm{tr}}
\newcommand{\triv}{\mathrm{triv}}

\newcommand{\sfZ}{\mathsf{Z}}
\newcommand{\sfe}{\mathsf{e}}
\newcommand{\sfm}{\mathsf{m}}
\newcommand{\sfp}{\mathsf{p}}
\newcommand{\sfs}{\mathsf{s}}

\newcommand{\la}{\langle}
\newcommand{\ra}{\rangle}
\newcommand{\wtilde}{\widetilde}

\title{Approximate finite freeness of matrices from their transposes}

\author{Jacob Campbell}
\address[Jacob Campbell]{New York University Abu Dhabi, Division of Science, Abu Dhabi, United Arab Emirates}
\email{jdc10025@nyu.edu}

\author{Daniel Perales}
\address[Daniel Perales]{University of Texas Rio Grande Valley, School of Mathematics and Statistical Sciences, Brownsville TX 78500, United States}
\email{daniel.peralesanaya@utrgv.edu}

\author{Mihai Popa}
\address[Mihai Popa]{University of Texas at San Antonio, Department of Mathematics, San Antonio TX 78249, United States}
\email{mihai.popa@utsa.edu}

\begin{document}

\maketitle

\begin{abstract}
    Let $X:=UAU^*$ be an $n\times n$ random matrix, where $A$ is diagonal and $U$ is Haar unitary. The expected characteristic polynomials of linear combinations $y_1 X+ y_2 X^T$, and of the product $XX^T$, induce new operations on polynomials that are closely related to the finite free additive and multiplicative convolutions. We find explicit formulas for these new operations on polynomials involving $2$-permanents, which are analogous to the quadrature formulas for finite free convolution. We establish real-rootedness results for these operations, and we prove that they are related to free convolutions in the limit $n \to \infty$. Our proofs draw from a range of different areas, including combinatorial representation theory, real stability, and concentration inequalities.
\end{abstract}

\setcounter{tocdepth}{1}
\hypersetup{bookmarksdepth=2}
\tableofcontents

\section{Introduction}

Let $A$ and $B$ be $n\times n$ real diagonal deterministic matrices and let $U$ and $V$ be independent $n\times n$ Haar unitary random matrices. A standard result from Voiculescu's free probability theory \cite{VDN} states that the random matrices $X:=UAU^*$ and $Y:=VBV^*$ are asymptotically free when $n\to\infty$. In particular, the spectrum of $X+Y$ is approximated by the free additive convolution $\boxplus$ of the limiting measures of $X$ and $Y$. Similarly, when $B$ has only positive entries, the spectrum of the product $Y^{1/2}XY^{1/2}$ can be approximated using the free multiplicative convolution $\boxtimes$.

Finite free probability, initiated by Marcus, Spielman, and Srivastava \cite{MSS22}, has emerged as a powerful analogue of free probability where the size $n$ of the matrices is fixed. Instead of analyzing the whole spectrum of the random matrix, one looks at expected characteristic polynomial, whose empirical root distribution is a deterministic discrete measure. Denoting by $c_x(M):=\det(xI-M)$ the characteristic polynomial of the matrix $M$, for the addition of matrices, there are operations $\boxplus_n$ and $\boxtimes_n$ on polynomials such that
\[ \bE c_x(X+Y) = c_x(A) \boxplus_n c_x(B) \text{ and } \bE c_x(XY) = c_x(A) \boxtimes_n c_x(B) \text{.} \]
Thus, the operations of addition and multiplication of matrices induce a pair of convolution operations on polynomials of degree $n$.

In this paper we continue this line of study by looking at the fixed $n$ version of another well-known result \cite{MP16} in free probability: a random matrix of the form $X := UAU^*$ is asymptotically free from its transpose $X^T$. 

For the finite version, we study the expected characteristic polynomials of linear combinations $y_1 X+ y_2 X^T$, and of the product $XX^T$, and we find explicit formulas for these operations on polynomials. With these operations, there are two immediate natural questions: whether they preserve real-rootedness, and how they are related to free probability in the limit. To answer these apparently harmless questions, we use and develop new tools from a range of different areas, including combinatorial representation theory, real stability, and concentration inequalities. This highlights the place of finite free probability at the intersection of combinatorics, analysis, and probability. 

In the remainder of this section we will introduce our new operations on polynomials and the main results, with an emphasis on the analogy with the finite free convolutions from \cite{MSS22}.

\subsection{Expected characteristic polynomials and permanents}

Our starting point is the definition of finite free convolutions using permanents. Recall that the \emph{$\alpha$-permanent} of a matrix $X = (x_{ij})_{i,j=1}^n$ is defined by
\[ \Per_{\alpha}(X) := \sum_{\sigma \in S_n} \alpha^{\#(\sigma)} \prod_{i=1}^n x_{i \sigma(i)} \text{.} \]
For polynomials $p(x) = \prod_{i=1}^n (x-a_i)$ and $q(x) = \prod_{i=1}^n (x-b_i)$, the finite free convolutions can be defined by
\[ p \boxplus_n q := \frac{1}{n!} \Per_{1}(x-a_i-b_j)_{i,j=1}^n \text{ and } p \boxtimes_n q := \frac{1}{n!} \Per_{1}(x-a_i b_j)_{i,j=1}^n \text{,} \]
as indicated in \cite[Theorem 2.11]{MSS22}.

Using a quadrature theorem \cite[Section 2]{MSS22}, there is an alternative definition in terms of expected characteristic polynomials. If $A$ and $B$ are normal $n \times n$ matrices with $p(x) = c_x(A)$ and $q(x) = c_x(B)$, then
\[ p \boxplus_n q =\bE c_x(A+UBU^*) \text{ and } p \boxtimes_n q=\bE c_x(AUBU^*) \]
where $U$ is a Haar random $n \times n$ unitary matrix. This is the random matrix interpretation mentioned above, after using the invariance of Haar measure to reduce to a single random rotation.

With this in mind, we introduce our two main operations on polynomials which encode the expected characteristic polynomials of linear combinations $y_1 X+ y_2 X^T$ and the product $XX^T$:

\begin{undefn}
    For a polynomial $p(x) = \prod_{i=1}^n (x-a_i)$, define
    \[ \cS_n^{y_1,y_2}(p) = \frac{1}{(n+1)!} \Per_{2}(x-y_1a_i-y_2a_j)_{i,j=1}^n \]
    and
    \[ \cT_n(p) = \frac{1}{(n+1)!} \Per_{2}(x-a_ia_j)_{i,j=1}^n \text{.} \]
    We will use the simplified notation $\cS_n := \cS_n^{1,1}$ for the sum, and $\cD_n := \cS_n^{1,-1}$ for the difference.
\end{undefn}

\begin{unthm}
\label{thm:transpose.intro}
    Let $A = \diag(a_1,\ldots,a_n)$ and let $U$ be a Haar random unitary $n \times n$ matrix. Then
    \[ \cS_n^{y_1,y_2}(p) = \bE c_x(y_1(UAU^*) + y_2(UAU^*)^T) \]
    and
    \[ \cT_n(p) = \bE c_x((UAU^*)(UAU^*)^T) \text{.} \]
\end{unthm}

In Sections \ref{sec:SumFormula} and \ref{sec:ProductFormula}, we will use Weingarten calculus and other tools from combinatorial representation theory to prove \cref{thm:transpose.intro}.

Notice that this is really a quadrature result analogous to \cite{MSS22}. Indeed, consider the 2-Ewens distribution on the symmetric group $S_n$ determined by setting $\sigma \mapsto \frac{2^{\#(\sigma)}}{(n+1)!}$, where $\#(\sigma)$ denotes the number of cycles of $\sigma$. Then
\[ \bE_P c_x(y_1 A + y_2 PAP^*) = \bE_U c_x(y_1 (UAU^*) + y_2 (UAU^*)^T) \]
and
\[ \bE_P c_x(APAP^*) = \bE_U c_x((UAU^*) (UAU^*)^T) \]
where $P$ is a random permutation matrix drawn according to the 2-Ewens distribution. 

\subsection{Real roots}

Expanding the permanent formulas for $\boxplus_n$ and $\boxtimes_n$, one can derive explicit formulas in terms of the coefficients of the polynomials, which was the original definition in \cite[Section 1.1]{MSS22}. Indeed, for a polynomial of degree $n$ we write
\begin{equation}
    \label{eq:coef.intro}
    p(x) = \sum_{k=0}^n x^{n-k} (-1)^k \sfe_k(p) \text{,}
\end{equation}
so that $\sfe_k(p)$ is the $k$-th elementary symmetric polynomial in the roots of $p$. Then we have
\begin{equation}
    \label{eq:conv.coef.intro}
    \sfe_k(p \boxplus_n q) = \sum_{i+j=k} \frac{(n)_k}{(n)_i (n)_j} \sfe_i(p) \sfe_j(q) \text{ and } \sfe_k(p \boxtimes_n q) = \frac{1}{\binom{n}{k}} \sfe_k(p) \sfe_k(q)
\end{equation}
for $0 \leq k \leq n$, where $(n)_k = n(n-1) \cdots (n-k+1)$ is the $k$-th falling factorial.
    
In this form, one can identify $\boxplus_n$ and $\boxtimes_n$ as classical polynomial convolutions studied a century ago by Walsh \cite{W22} and Szeg\"{o} \cite{S22}. They showed, among other things, that $p \boxplus_n q$ is real-rooted whenever $p$ and $q$ are real-rooted, and that $p \boxtimes_n q$ is positive-rooted whenever $p$ and $q$ are positive-rooted. We have analogous results for our new operations.

\begin{unthm}
    \label{thm:realroots.intro}
    If $p$ is real-rooted, then $\cS_n(p)$ and $\cD_n(p)$ are real-rooted. If $p$ is positive-rooted, then $\cT_n(p)$ is positive-rooted.
\end{unthm}

We prove this in \cref{sec:RealRootedness}. The proof for $\cD_n$ relies on an interesting connection between $\cD_n(p)$ and the polynomial $\Sym(p):=p(x)\boxplus_n p(-x)$ that was studied in \cite[Section 3.2]{CMP}. 

The result for $\cS_n$ follows easily from the result for $\cT_n$, while the proof for $\cT_n$ is considerably more challenging. Our approach heavily relies on the real stability theory developed in \cite{BB09,BB10}, see also the survey \cite{Wagner2011}. Recall that a polynomial $P \in \bR[z_1,\ldots,z_n]$ is said to be \emph{real stable} if $P(z_1,\ldots,z_n) \neq 0 $ whenever $z_1,\ldots,z_n \in \bH^+:=\{z\in\bC: \Im z>0\}$. Using the aforementioned tools, in \cref{sec:Stability} we prove the following, which might be of independent interest.

\begin{unthm}
    \label{thm:PermanentStable.intro}
    The polynomial $\Per_2(z_i+z_j)_{i,j=1}^n$ is real stable in $z_1,\ldots,z_n$.
\end{unthm}

It is also true that $\cS_n^{y_1,y_2}(p)$ is real-rooted for all $y_1,y_2 \in \bR$ whenever $p$ is real-rooted. However, the proof is more involved and requires the use of more sophisticated tools, and we will address this question in future work.

We also obtain formulas for our operations in terms of the coefficients: using the notation from \eqref{eq:coef.intro}, we have
\[ \sfe_k(\cT_n(p)) = \frac{(k+1)!}{(n+1)_k} (\sfe_k(p)^2 - \sfe_{k-1}(p) \sfe_{k+1}(p)) \text{,} \]
proved in \cref{thmp:TransposeMult}. This operation is similar to one that has been studied by Br\"{a}nd\'{e}n in \cite{branden2011iterated}, except it has weights that do not directly fit into that paper's framework because they depend on $k$. However, using multiplicative convolution with a positive-rooted polynomial one can use \cref{thm:realroots.intro} to provide an alternative proof of \cite[Conjecture 1.1]{branden2011iterated}.

For the formula for the coefficients of $\cS_n^{y_1,y_2}(p)$ in terms of the coefficients of $p$, see \cref{thmp:TransposeSum}.

\subsection{Approximating free probability}

In \cite{M21,AP18} it was shown that when $n \to \infty$, the finite free additive convolution $\boxplus_n$ tends to the free additive convolution $\boxplus$. Similarly, in \cite{AGP23} it was shown that $\boxtimes_n$ tends to $\boxtimes$. Based on the random matrix interpretations of $\cS_n$ and $\cT_n$, one would expect that when $n \to \infty$ they tend to the corresponding free convolutions. We show that this is indeed the case.

\begin{unthm}
    For $n \geq 1$, let $p_n$ be a real-rooted polynomial of degree $n$, suppose that the roots of $p_n$ are uniformly bounded, and suppose that there is a measure $\mu$ such that $\rho(p_n) \to \mu$ weakly. Then $\cS_n(p_n) \to \mu \boxplus \mu$ weakly. If $p_n$ is positive-rooted for all $n \geq 1$, then $\cT_n(p_n) \to \mu \boxtimes \mu$ weakly.
\end{unthm}

We derive this result in \cref{sec:Convergence} as a corollary of \cref{thm:Convergence}, which applies to any self-adjoint bivariate polynomial in the matrices $X$ and $X^T$. To prove it, we use the asymptotic freeness result of \cite{MP16}, together with a Hilbert-Schmidt norm estimate that relies on the logarithmic Sobolev inequality of Meckes and Meckes \cite[Appendix, Theorem 15]{MM13}. It is worth pointing out that our approach does not require that the corresponding expected characteristic polynomial preserves real roots, see \cref{ssec:nonreal}.

Apart from the introduction and section of preliminaries, this paper is organized as follows: in \cref{sec:SumFormula} and \cref{sec:ProductFormula}, we prove the algebraic formulas for the expected characteristic polynomials of $y_1 X + y_2 X^T$ and $XX^T$. In \cref{sec:Stability}, we prove the real stability of the 2-permanent, which is then used in \cref{sec:RealRootedness} to show that the operations $\cS_n$ and $\cT_n$ preserve real-rootedness. Finally, in \cref{sec:Convergence} we prove that they converge to free convolutions.

\section{Preliminaries}

In this paper, for a matrix $X \in M_n(\bC)$, we write $X^T$ for the ordinary transpose, $\overline{X}$ for the entrywise conjugate, and $X^*$ for the adjoint. We write $\Tr$ for the ordinary trace, $\tr$ for the normalized trace, $\| \cdot \|_{\op}$ for the operator norm, and $\| X \|_{\HS} = (\Tr(X^* X))^{1/2}$ for the Hilbert-Schmidt norm.

When working with $2$-permanents, we will often depend on the following lemma:

\begin{lem}
    \label{lem:GeneralizedEwensSum}
    For $0 \leq k \leq n$ and $I,J \subseteq [n]$ with $|I|=|J|=k$, we have
    \[ \sum_{\substack{\sigma \in S_n \\ \sigma(I) = J}} 2^{\#(\sigma)} = \frac{(k+1)! (n-k+1)!}{|I \setminus J| + 1} \text{.} \]
    In particular, we have $\sum_{\sigma \in S_n} 2^{\#(\sigma)} = (n+1)!$, so $\sigma \mapsto \frac{2^{\#(\sigma)}}{(n+1)!}$ determines a probability measure on $S_n$, this is known as the 2-Ewens distribution.
\end{lem}
\begin{proof}
    The identity $\sum_{\sigma \in S_n} 2^{\#(\sigma)} = (n+1)!$ is well known, and we will use it to prove the more general claim. For $i \in I \cap J$, define
    \[ f_i : \{ \sigma \in S_n : \sigma(I)=J \} \to \{ \sigma \in S_n : \sigma(I \setminus \{ i \}) = J \setminus \{ i \}, \sigma(i) = i \} \]
    by letting $f_i(\sigma)$ be the permutation obtained from $\sigma$ by removing $i$ from the cycle decomposition and setting $\sigma(i) = i$. This map is $k$-to-one and
    \[ \#(f_i(\sigma)) = \begin{cases}
        \#(\sigma) & \text{if } \sigma(i) = i \\
        \#(\sigma)+1 & \text{if } \sigma(i) \neq i
    \end{cases} \]
    so
    \begin{align*}
        \sum_{\substack{\sigma \in S_n \\ \sigma(I) = J}} 2^{\#(\sigma)} &= \sum_{\substack{\sigma \in S_n \\ \sigma(I \setminus \{ i \}) = J \setminus \{ i \} \\ \sigma(i) = i}} \sum_{\tau \in f_i^{-1}(\sigma)} 2^{\#(\tau)} \\
                                                                         &= \sum_{\substack{\sigma \in S_n \\ \sigma(I \setminus \{ i \}) = J \setminus \{ i \} \\ \sigma(i) = i}} (2^{\#(\sigma)} + (k-1)2^{\#(\sigma)-1}) \\
                                                                         &= (k+1) \sum_{\substack{\sigma \in S_n \\ \sigma(I \setminus \{ i \}) = J \setminus \{ i \} \\ \sigma(i) = i}} 2^{\#(\sigma)-1} \text{.}
    \end{align*}
    To remove all the elements of $I \cap J$, we apply this argument $m := |I \cap J|$ times, which gives
    \begin{align*}
        \sum_{\substack{\sigma \in S_n \\ \sigma(I)=J}} 2^{\#(\sigma)} &= \frac{(k+1)!}{(k-m+1)!} \sum_{\substack{\sigma \in S_n \\ \sigma(I \setminus J) = J \setminus I \\ \left. \sigma \right|_{I \cap J} = e}} 2^{\#(\sigma)-m} \\
                                                                       &= \frac{(k+1)!}{k-m+1} \sum_{\sigma \in S_{n-k}} 2^{\#(\sigma)} \\
                                                                       &= \frac{(k+1)!}{k-m+1} (n-k+1)!
    \end{align*}
        since $\left. \sigma \right|_{I \cap J} = e$ accounts for $m$ fixed points, and there are $(k-m)!$ ways to pair $I \setminus J$ with $J \setminus I$.
\end{proof}

\subsection{Polynomials and measures}

\begin{nota}
    Let $\cP_n$ be the set of univariate polynomials with degree at most $n$. For a set $K \subseteq \bC$, let $\cP_n(K)$ be the set of polynomials in $\cP_n$ whose roots are all contained in $K$. Similarly, for $K \subseteq \bC$, let $\cM(K)$ be the set of probability measures on $\bC$ whose support is contained in $K$. For $\mu \in \cM(\bR)$ and $\gamma \in \bR$, let $D_{\gamma} \mu$ be the image of $\mu$ under $t \mapsto \gamma t$.

    For a monic polynomial $p$ of degree $n$, we will write the coefficients as follows:
    \[ p(x) = \sum_{k=0}^n x^{n-k} (-1)^k \sfe_k(p) \text{.} \]
    The coefficient $\sfe_k(p)$ is the $k$-th elementary symmetric polynomial in the roots of $p$.

    For a matrix $X$, we will use the notation $c_x(X) = \det(xI-X)$ for the characteristic polynomial. We will write $\sfe_k(X) := \sfe_k(c_x(X))$, i.e. for the $k$-th elementary symmetric polynomial in the eigenvalues of $X$. By \cite[Theorem 1.2.16]{HJ-book}, we have
    \[ \sfe_k(X) = \sum_{\substack{S \subseteq [n] \\ |S|=k}} \det(X(S,S)) \]
    for $0 \leq k \leq n$.
\end{nota}

\begin{nota}
    Let $p$ be a polynomial with degree $n$ and let $\lambda_1,\ldots,\lambda_n$ be the roots, counting multiplicity. The \emph{empirical root distribution} of $p$ is the measure
    \[ \rho(p) := \frac{1}{n} \sum_{i=1}^n \delta_{\lambda_i} \text{.} \]
    Similarly, if $A$ is an $n \times n$ matrix with eigenvalues $\lambda_1,\ldots,\lambda_n$, counting multiplicity, then the \emph{empirical spectral distribution} of $A$ is the measure
    \[ \rho(A) := \frac{1}{n} \sum_{i=1}^n \delta_{\lambda_i} \text{.} \]
\end{nota}

\subsection{Representations of symmetric groups}

For a textbook account of the representation theory of finite symmetric groups, we suggest \cite{CST-book}. In this section we will review the elements that will be used in this paper.

\begin{nota}[Young diagrams]
    Let $\bY_k$ be the set of Young diagrams with $k$ boxes. For $0 \leq p \leq \lfloor k/2 \rfloor$, let $2_k^p := (2^p,1^{k-2p}) \in \bY_k$.

    For $\sigma \in S_k$, let $t(\sigma) \in \bY_k$ be the cycle type of $\sigma$. We will use the following well-known fact \cite[Example I.2.9a]{Macdonald-book}: for $\lambda \in \bY_k$, the number of permutations $\sigma \in S_k$ with $t(\sigma) = \lambda$ is $\frac{k!}{z_{\lambda}}$ where $z_{\lambda} := \prod_{i \geq 1} i^{m_i(\lambda)} m_i(\lambda)!$ and $m_i(\lambda)$ is the multiplicity of $i$ in $\lambda$.

    We will use the following relation on $\bY_k$, called the \emph{dominance ordering}: $\mu \trianglelefteq \lambda$ when $\sum_{i=1}^m \mu_i \leq \sum_{i=1}^m \lambda_i$ for all $m \geq 1$.
\end{nota}

\begin{nota}[Representations of $S_k$]
    For $\lambda \in \bY_k$, let $V^{\lambda}$ be the irreducible representation of the symmetric group $S_k$ labeled by $\lambda$, and let $\chi^{\lambda}$ be its character. Let $\dim(\lambda)$ be the dimension of $V^{\lambda}$.
\end{nota}

\begin{prop}[{\cite[Theorem 4.2.14]{CST-book}}]
    \label{prop:dimhook}
    For $\lambda \in \bY_k$, we have
    \[ \dim(\lambda) = \frac{k!}{\prod_{(i,j) \in \lambda} h_{\lambda}(i,j)} \]
    where $h_{\lambda}(i,j)$ is the \emph{hook length} of the $(i,j)$-th box of $\lambda$. In particular, we have
    \[ \dim(2_k^p) = \frac{k! (k-2p+1)}{p! (k-p+1)!} \text{.} \]
\end{prop}

\subsubsection{Symmetric functions}

\begin{nota}[Monomial symmetric polynomials]
    Let $\lambda = (\lambda_1,\ldots,\lambda_l) \in \bY_k$ with $\ell(\lambda) \leq n$ and let $\Orb(\lambda)$ be the set of distinct permutations of $(\lambda_1,\ldots,\lambda_l,0^{n-l})$. Then $\sfm_{\lambda}(x_1,\ldots,x_n) := \sum_{I \in \Orb(\lambda)} x_1^{I_1} \cdots x_n^{I_n}$ is called the \emph{monomial} symmetric polynomial labeled by $\lambda$. In the case $\ell(\lambda) > n$, we set $\sfm_{\lambda}(x_1,\ldots,x_n) = 0$. 
\end{nota}

\begin{nota}[Schur polynomials]
    For $\lambda \in \bY_k$, let $\SST(\lambda)$ be the set of semistandard Young tableaux, meaning tableaux whose rows are non-decreasing and whose columns are strictly increasing. For $T \in \SST(\lambda)$, the \emph{weight} of $T$ is $\omega(T) = (\omega_1(T),\ldots,\omega_k(T))$ where $\omega_i(T)$ is the number of $i$s that appear in $T$. The polynomial $\sfs_{\lambda}(x_1,\ldots,x_k) := \sum_{T \in \SST(\lambda)} x_1^{\omega_1(T)} \cdots x_k^{\omega_k(T)}$ is called the \emph{Schur polynomial} labeled by $\lambda$.
\end{nota}

\begin{prop}[{\cite[Theorem 4.3.3]{CST-book}}]
    \label{prop:hookcontent}
    For $\lambda \in \bY_k$, we have
    \[ \sfs_{\lambda}(1^n) = \frac{\dim(\lambda)}{k!} \prod_{(i,j) \in \lambda} (n+c_{\lambda}(i,j)) \]
    where $c_{\lambda}(i,j) := j - i$ is the \emph{content} of the $(i,j)$-th box of $\lambda$. In particular, we have
    \[ \sfs_{2_k^p}(1^n) = \frac{k-2p+1}{p!(k-p+1)!} (n+1)_p (n)_{k-p} \text{.} \]
\end{prop}

\begin{nota}
    For $\mu,\nu \in \bY_k$, the \emph{Kostka number} $K(\mu,\nu)$ is defined to be the number of semistandard tableaux $T \in \SST(\mu)$ with $\omega(T) = \nu$.
\end{nota}

\begin{prop}[{\cite[Proposition I.6.7.i]{Macdonald-book}}]
    \label{prop:EMtransition}
    We have
    \[ \sfe_{\lambda} = \sum_{\mu \in \bY_k} \left( \sum_{\nu \in \bY_k} K(\nu,\lambda) K(\nu^T,\mu) \right) \sfm_{\mu} \]
    for $\lambda \in \bY_k$. In particular, for $0 \leq p \leq \lfloor k/2 \rfloor$, we have
    \[ \sfe_{(k-p,p)} = \sum_{0 \leq q \leq p} \binom{k-2q}{p-q} \sfm_{2_k^q} \text{.} \]
\end{prop}

\subsubsection{Induced characters}

In this paper, we will work directly with characters rather than representations, so we will only review this topic at the level of characters.

\begin{nota}
    Let $G$ be a finite group and let $H$ be a subgroup of $G$. If $\chi$ is a character of $G$, then the \emph{restriction} of $\chi$ to $H$ is defined by straightforward restriction as a function, and is denoted by $\Res_H^G \chi$. Conversely, if $\phi$ is a character of $H$, the \emph{induction} of $\phi$ to $G$, denoted by $\Ind_H^G \phi$, is defined by
    \[ \Ind_H^G \phi(x) = \frac{1}{|H|} \sum_{\substack{y \in G \\ y^{-1} x y \in H}} \phi(y^{-1} x y) \]
    for $x \in G$.
\end{nota}

\begin{thm}[{\cite[Theorem 1.6.11]{CST-book}}]
    \label{thm:Frobenius}
    Let $G$ be a finite group and let $H$ be a subgroup of $G$. Let $\chi_1$ be a character of $H$ and let $\chi_2$ be a character of $G$. Then
    \[ \la \chi_1,\Res_H^G \chi_2 \ra_H = \la \Ind_H^G \chi_1,\chi_2 \ra_G \text{.} \]
\end{thm}

We will also need some detailed information about restricted and induced representations involving subgroups of $S_k$ of the form $S_{k-r} \times S_r$.

\begin{prop}[{\cite[Theorem 3.6.11]{CST-book}}]
    \label{prop:IndSign}
    For $0 \leq r \leq k$, we have
    \[ \Ind_{S_{k-r} \times S_r}^{S_k}(\chi^{1^{k-r}} \otimes \chi^{1^r}) = \sum_{q=0}^r K((k-q,q),(k-r,r)) \chi^{2_k^q} \text{.} \]
\end{prop}

\subsection{Weingarten calculus}

In this paper, we will need to compute integrals over the unitary group $\cU_n$ of polynomials in the following functions:

\begin{nota}
    For $1 \leq i,j \leq n$, let $u_{ij} : \cU_n \to \bC$ be the function which returns the $(i,j)$-th entry of a unitary matrix.
\end{nota}

\begin{thm}[\cite{C03,CS06}]
    \label{thm:Weingarten}
    There is a function $\Wg_{k,n} : S_k \to \bC$ such that for all $k \geq 0$ and $\bfi,\bfj : [k] \to [n]$ and $\bfi',\bfj' : [k] \to [n]$, we have
    \[ \int_{\cU_n} u_{\bfi(1) \bfj(1)} \cdots u_{\bfi(k) \bfj(k)} \overline{u_{\bfi'(1) \bfj'(1)}} \cdots \overline{u_{\bfi'(k) \bfj'(k)}} \, dU = \displaystyle\sum_{\substack{\alpha,\beta \in S_k \\ \bfi = \bfi' \circ \alpha \\ \bfj = \bfj' \circ \beta}} \Wg_{k,n}(\alpha^{-1} \beta)\text{.} \]
    $\Wg_{k,n}$ is a class function on $S_k$, and it has the expansion
    \[ \Wg_{k,n} = \frac{1}{k!^2} \sum_{\substack{\lambda \in \bY_k \\ \ell(\lambda) \leq n}} \frac{\dim(\lambda)^2}{\sfs_{\lambda}(1^n)} \chi^{\lambda} \text{.} \]
\end{thm}

\section{\texorpdfstring{Expected characteristic polynomial of a linear combination}{Linear combination}}
\label{sec:SumFormula}

Recall from the introduction that for a polynomial $p(x) = \prod_{i=1}^n (x-a_i)$, we define
\[ \cS_n^{y_1,y_2}(p): = \frac{1}{(n+1)!} \Per_2(x-y_1 a_i - y_2 a_j)_{i,j=1}^n \text{.} \]
In this section we will prove the first part of \cref{thm:transpose.intro}:

\begin{thm}
    \label{thm:TransposeSum}
    Let $p$ be a monic polynomial of degree $n$ and write $p(x) = c_x(A)$ with $A = \diag(a_1,\ldots,a_n)$. Then
    \[ \bE c_x(y_1 (UAU^*) + y_2 (UAU^*)^T) = \cS_n^{y_1,y_2}(p) \]
    where $U$ is a Haar random $n \times n$ unitary matrix.
\end{thm}

\begin{rem}
    \label{rem:SumPolar}
    Using our algebraic formula in \cref{thm:TransposeSum}, the polynomial $\cS_n^{y_1,y_2}(p)$ can be written in terms of polar derivatives. For the sake of simplicity, we will only reproduce this formula in the case $y_1=y_2=1$. With $D_0 p(x) := np(x) - xp'(x)$, the polar derivative of $p$ at $0$, we get
    \[ \cS_n(p) = p \boxplus_n p - \frac{1}{n+1} \left( 2D_0p \boxplus_n D_0p - \frac{1}{2} D_0^2(p \boxplus_n p) \right) \text{.} \]
\end{rem}

To prove \cref{thm:TransposeSum}, we will work with coefficients, before relating them back to the $2$-permanent:

\begin{thmp}{thm:TransposeSum}
    \label{thmp:TransposeSum}
    We have
    \begin{align*}
        \bE \sfe_k(y_1 (UAU^*) + y_2(UAU^*)^T) &= \sum_{j=0}^{\lfloor k/2 \rfloor} \frac{(n)_k}{(n+1)_j (n)_{k-j}} \left( \sum_{r=j}^{k-j} y_1^r y_2^{k-r} \right) \\
        &\qquad (\sfe_j(A) \sfe_{k-j}(A) - \sfe_{j-1}(A) \sfe_{k-j+1}(A))
    \end{align*}
    for $0 \leq k \leq n$.
\end{thmp}

\subsection{Application of Weingarten calculus}
\label{ssec:sum-weingarten}

Let
\[ Y := y_1 (UAU^*) + y_2 (UAU^*)^T = y_1 UAU^* + y_2 \overline{U} A^T U^T \text{.} \]
We have
\[ \sfe_k(Y) = \sum_{\substack{S \subseteq [n] \\ |S|=k}} \det(Y(S,S)) \]
and the $(i,j)$-th entry of $Y$ is $\sum_{p=1}^n (y_1 u_{ip} a_p \overline{u_{jp}} + y_2 \overline{u_{ip}} a_p u_{jp})$ so for each $S$, the summand is
\begin{align*}
    &\quad \det(Y(S,S)) \\
    &= \sum_{\sigma \in \Sym(S)} \sgn(\sigma) \prod_{i \in S} \left( \sum_{p=1}^n (y_1 u_{ip} a_p \overline{u_{\sigma(i) p}} + y_2 \overline{u_{ip}} a_p u_{\sigma(i) p}) \right) \\
    &= \sum_{\sigma \in \Sym(S)} \sgn(\sigma) \sum_{\bfp : S \to [n]} \prod_{i \in S} (y_1 u_{i \bfp(i)} a_{\bfp(i)} \overline{u_{\sigma(i) \bfp(i)}} + y_2 \overline{u_{i \bfp(i)}} a_{\bfp(i)} u_{\sigma(i) \bfp(i)}) \\
    &= \sum_{\sigma \in \Sym(S)} \sgn(\sigma) \sum_{\bfp : S \to [n]} \sum_{R \subseteq S} y_1^{|R|} y_2^{|S \setminus R|} \\
    &\qquad \prod_{i \in R} u_{i \bfp(i)} a_{\bfp(i)} \overline{u_{\sigma(i) \bfp(i)}} \prod_{i \in S \setminus R} \overline{u_{i \bfp(i)}} a_{\bfp(i)} u_{\sigma(i) \bfp(i)} \\
    &= \sum_{\sigma \in \Sym(S)} \sgn(\sigma) \sum_{\bfp : S \to [n]} \left( \prod_{i \in S} a_{\bfp(i)} \right) \sum_{R \subseteq S} y_1^{|R|} y_2^{|S \setminus R|} \\
    &\qquad \prod_{i \in R} u_{i \bfp(i)} \overline{u_{\sigma(i) \bfp(i)}} \prod_{i \in S \setminus R} \overline{u_{i \bfp(i)}} u_{\sigma(i) \bfp(i)} \text{.}
\end{align*}
To compute the expectation over $\cU_n$, we will use \cref{thm:Weingarten}.

\begin{lem}
    For $\sigma \in \Sym(S)$ and $R \subseteq S$, define $\bfi,\bfi' : S \to [n]$ by
    \[ \bfi(i) = \begin{cases}
        i & \text{if } i \in R \\
        \sigma(i) & \text{if } i \in S \setminus R
    \end{cases} \text{ and } \bfi'(i) = \begin{cases}
        \sigma(i) & \text{if } i \in R \\
        i & \text{if } i \in S \setminus R
    \end{cases} \]
    for $i \in S$. Then
    \[ \{ \pi \in \Sym(S) : \bfi = \bfi' \circ \pi \} = \{ \alpha^{-1} \beta : \alpha \in \Sym(R), \beta \in \Sym(S \setminus R), \sigma = \alpha \beta \} \text{.} \]
\end{lem}
\begin{proof}
    First suppose that $\sigma = \alpha \beta$ with $\alpha \in \Sym(R)$ and $\beta \in \Sym(S \setminus R)$. Then for $i \in S$, we have two cases:
    \begin{itemize}
        \item if $i \in R$, then $\alpha^{-1}(i) \in R$ and
            \[ \bfi'(\alpha^{-1} \beta(i)) = \bfi'(\alpha^{-1}(i)) = \sigma(\alpha^{-1}(i)) = \alpha \beta \alpha^{-1}(i) = \beta(i) = i = \bfi(i) \text{;} \]
        \item if $i \in S \setminus R$, then $\beta(i) \in S \setminus R$ and
            \[ \bfi'(\alpha^{-1} \beta(i)) = \bfi'(\beta(i)) = \beta(i) = \alpha \beta(i) = \sigma(i) = \bfi(i) \text{.} \]
    \end{itemize}
    This shows the reverse inclusion.

    For the forward inclusion, take $\pi \in \Sym(S)$ with $\bfi = \bfi' \circ \pi$. The task is to show that $R$ and $S \setminus R$ are $\pi$-invariant. For this, take $i \in S$. Again, there are two cases:
    \begin{itemize}
        \item if $i \in R$, then $\bfi'(\pi(i)) = \bfi(i) = i$ and if $\pi(i) \notin R$, then $\bfi'(\pi(i)) = \pi(i)$ so $\pi(i) = i$ which is a contradiction;
        \item if $i \in S \setminus R$, then $\bfi'(\pi(i)) = \bfi(i) = \sigma(i)$ and if $\pi(i) \notin S \setminus R$, i.e. $\pi(i) \in R$, then $\bfi'(\pi(i)) = \sigma(\pi(i))$ and $\sigma(\pi(i)) = \sigma(i)$, i.e. $\pi(i) = i$ which is again a contradiction.
    \end{itemize}
    So we have shown that if $\bfi = \bfi' \circ \pi$, then $\pi$ leaves $R$ and $S \setminus R$ invariant.
\end{proof}

Now, \cref{thm:Weingarten} shows that
\begin{align*}
    \bE \left( \prod_{i \in R} u_{i \bfp(i)} \overline{u_{\sigma(i) \bfp(i)}} \prod_{i \in S \setminus R} \overline{u_{i \bfp(i)}} u_{\sigma(i) \bfp(i)} \right) &= \sum_{\substack{\pi \in \Sym(S) \\ \bfi = \bfi' \circ \pi}} \sum_{\substack{\tau \in \Sym(S) \\ \bfp = \bfp \circ \tau}} \Wg_{k,n}(\pi^{-1} \tau) \\
                                                                                                                                                                   &= \sum_{\substack{\alpha \in \Sym(R) \\ \beta \in \Sym(S \setminus R) \\ \sigma = \alpha \beta}} \sum_{\substack{\tau \in \Sym(S) \\ \bfp = \bfp \circ \tau}} \Wg_{k,n}(\beta^{-1} \alpha \tau) \text{.}
\end{align*}
Putting all of this together, we have shown that
\begin{align*}
    \bE \sfe_k(Y) &= \sum_{\substack{S \subseteq [n] \\ |S|=k}} \sum_{\sigma \in \Sym(S)} \sgn(\sigma) \sum_{\bfp : S \to [n]} \left( \prod_{i \in S} a_{\bfp(i)} \right) \sum_{R \subseteq S} y_1^{|R|} y_2^{|S \setminus R|} \\
    &\qquad \sum_{\substack{\alpha \in \Sym(R) \\ \beta \in \Sym(S \setminus R) \\ \sigma = \alpha \beta}} \sum_{\substack{\tau \in \Sym(S) \\ \bfp = \bfp \circ \tau}} \Wg_{k,n}(\beta^{-1} \alpha \tau)
\end{align*}
and we need to compute $\Wg_{k,n}$. Applying the expansion from \cref{thm:Weingarten} to the above, we get
\begin{align*}
    \bE \sfe_k(Y) &= \frac{1}{k!^2} \sum_{\lambda \in \bY_k} \frac{\dim(\lambda)^2}{\sfs_{\lambda}(1^n)} \sum_{\substack{S \subseteq [n] \\ |S|=k}} \sum_{\sigma \in \Sym(S)} \sgn(\sigma) \sum_{\bfp : S \to [n]} \left( \prod_{i \in S} a_{\bfp(i)} \right) \\
                 &\qquad \sum_{R \subseteq S} y_1^{|R|} y_2^{|S \setminus R|} \sum_{\substack{\alpha \in \Sym(R) \\ \beta \in \Sym(S \setminus R) \\ \sigma = \alpha \beta}} \sum_{\substack{\tau \in \Sym(S) \\ \bfp = \bfp \circ \tau}} \chi^{\lambda}(\beta^{-1} \alpha \tau) \text{.}
\end{align*}
Observe that the condition $\bfp = \bfp \circ \tau$ only depends on $\bfp$ through $\ker(\bfp)$: it says $\bfp$ is constant on the cycles of $\tau$. So the above can be broken up as follows:
\begin{align}
    \bE \sfe_k(Y) &= \frac{1}{k!^2} \sum_{\lambda \in \bY_k} \frac{\dim(\lambda)^2}{\sfs_{\lambda}(1^n)} \sum_{\substack{S \subseteq [n] \\ |S|=k}} \sum_{\pi \in P(S)} \left( \sum_{\substack{\bfp : S \to [n] \\ \ker(\bfp) = \pi}} \prod_{i \in S} a_{\bfp(i)} \right) \label{eq:sum-premonomial} \\
                    &\qquad \sum_{\sigma \in \Sym(S)} \sgn(\sigma) \sum_{R \subseteq S} y_1^{|R|} y_2^{|S \setminus R|} \sum_{\substack{\alpha \in \Sym(R) \\ \beta \in \Sym(S \setminus R) \\ \sigma = \alpha \beta}} \sum_{\substack{\tau \in \Sym(S) \\ \tau \leq \pi}} \chi^{\lambda}(\beta^{-1} \alpha \tau) \text{.} \nonumber
\end{align}

\begin{lem}[{\cite[Lemma 4.4]{C22}}]
    \label{lem:C22-lem44}
    Let $S \subseteq [n]$ and $\pi \in P(S)$. Then
    \[ \sum_{\substack{\bfp : S \to [n] \\ \ker(\bfp) = \pi}} \prod_{i \in S} a_{\bfp(i)} = \frac{\ell(\mu)!}{|\Orb(\mu)|} \sfm_{\mu}(A) \]
    where $\mu = t(\pi)$ and $\Orb(\mu)$ is the set of distinct permutations of $\mu$.
\end{lem}

Now, in \eqref{eq:sum-premonomial}, since the dependence of the bracketed portion on $\pi$ is only through $t(\pi)$, \eqref{eq:sum-premonomial} can be written as
\begin{align}
    &\quad \frac{\binom{n}{k}}{k!^2} \sum_{\lambda \in \bY_k} \frac{\dim(\lambda)^2}{\sfs_{\lambda}(1^n)} \sum_{\mu \in \bY_k} \left( \frac{\ell(\mu)!}{|\Orb(\mu)|} \sfm_{\mu}(A) \right) \label{eq:sum-postmonomial} \\
    &\qquad \left( \sum_{\sigma \in \Sym(S)} \sgn(\sigma) \sum_{R \subseteq S} y_1^{|R|} y_2^{|S \setminus R|} \sum_{\substack{\alpha \in \Sym(R) \\ \beta \in \Sym(S \setminus R) \\ \sigma = \alpha \beta}} \sum_{\substack{\pi \in P(S) \\ t(\pi) = \mu}} \sum_{\substack{\tau \in \Sym(S) \\ \tau \leq \pi}} \chi^{\lambda}(\beta^{-1} \alpha \tau) \right) \text{.} \nonumber
\end{align}

\begin{lem}[{\cite[Proposition 4.6]{C22}}]
    \label{lem:C22-prop46}
    For $\lambda,\mu \in \bY_k$, there is a constant $C_{\lambda,\mu}$ such that
    \[ \sum_{\substack{\pi \in P(S) \\ t(\pi) = \mu}} \sum_{\substack{\tau \in \Sym(S) \\ \tau \leq \pi}} \chi^{\lambda}(\sigma \tau) = C_{\lambda,\mu} \chi^{\lambda}(\sigma) \text{.} \]
    The constants $C_{\lambda,\mu}$ have the following properties:
    \begin{enumerate}
        \item if $\mu \not\trianglelefteq \lambda$, then $C_{\lambda,\mu} = 0$;
        \item if $\lambda = 2_k^p$ and $\mu = 2_k^q$ with $0 \leq q \leq p \leq \lfloor k/2 \rfloor$, then
            \[ C_{\lambda,\mu} = \frac{p!}{(p-q)!} \binom{k-p+1}{q} \text{.} \]
    \end{enumerate}
\end{lem}

Using \cref{lem:C22-prop46}, we can continue processing \eqref{eq:sum-postmonomial}: it is equal to
\begin{align*}
    &\quad \frac{\binom{n}{k}}{k!^2} \sum_{\lambda \in \bY_k} \frac{\dim(\lambda)^2}{\sfs_{\lambda}(1^n)} \sum_{\substack{\mu \in \bY_k \\ \mu \trianglelefteq \lambda}} C_{\lambda,\mu} \frac{\ell(\mu)!}{|\Orb(\mu)|} \sfm_{\mu}(A) \\
    &\qquad \left( \sum_{R \subseteq S} y_1^{|R|} y_2^{|S \setminus R|} \sum_{\substack{\alpha \in \Sym(R) \\ \beta \in \Sym(S \setminus R)}} \sgn(\alpha \beta) \chi^{\lambda}(\beta^{-1} \alpha) \right) \text{.}
\end{align*}
We need to compute the bracketed sum, which is a straightforward representation-theoretical quantity.

\subsection{Frobenius reciprocity}

\begin{prop}
    \label{prop:sum-crux}
    For $S \subseteq [n]$ with $|S|=k$, we have
    \begin{align*}
        &\quad \sum_{R \subseteq S} y_1^{|R|} y_2^{|S \setminus R|} \sum_{\substack{\alpha \in \Sym(R) \\ \beta \in \Sym(S \setminus R)}} \sgn(\beta^{-1} \alpha) \chi^{\lambda}(\beta^{-1} \alpha) \\
        &= \begin{cases}
            k! \sum_{r=p}^{k-p} y_1^r y_2^{k-r} & \text{if } \lambda = 2_k^p, 0 \leq p \leq \lfloor k/2 \rfloor \\
            0 & \text{otherwise}
        \end{cases} \text{.}
    \end{align*}
\end{prop}

First, note that
\begin{align}
    &\quad \sum_{\substack{\alpha \in \Sym(R) \\ \beta \in \Sym(S \setminus R)}} \sgn(\beta^{-1} \alpha) \chi^{\lambda}(\beta^{-1} \alpha) \nonumber \\
    &= r! (k-r)! \la \Res_{S_{k-r} \times S_r}^{S_k} \chi^{1^k},\Res_{S_{k-r} \times S_r}^{S_k} \chi^{\lambda} \ra_{S_{k-r} \times S_r} \text{.} \label{eq:krr-innerproduct}
\end{align}
To compute the inner product in \eqref{eq:krr-innerproduct}, we will use \cref{thm:Frobenius} and \cref{prop:IndSign}: we have
\begin{align*}
    \la \Res_{S_{k-r} \times S_r}^{S_k} \chi^{1^k},\Res_{S_{k-r} \times S_r}^{S_k} \chi^{\lambda} \ra_{S_{k-r} \times S_r} &= \la \Ind_{S_{k-r} \times S_r}^{S_k} (\chi^{1^{k-r}} \otimes \chi^{1^r}),\chi^{\lambda} \ra_{S_k} \\
                                                                                                                           &= \sum_{q=0}^r K((k-q,q),(k-r,r)) \la \chi^{2_k^q},\chi^{\lambda} \ra \text{.}
\end{align*}

\begin{proof}[Proof of \cref{prop:sum-crux}]
    Compute
    \begin{align*}
        &\quad \sum_{R \subseteq S} y_1^{|R|} y_2^{|S \setminus R|} \sum_{\substack{\alpha \in \Sym(R) \\ \beta \in \Sym(S \setminus R)}} \sgn(\beta^{-1} \alpha) \chi^{\lambda}(\beta^{-1} \alpha) \\
        &= \sum_{r=0}^k y_1^r y_2^{k-r} \binom{k}{r} r! (k-r)! \la \Res_{S_{k-r} \times S_r}^{S_k} \chi^{1^k},\Res_{S_{k-r} \times S_r}^{S_k} \chi^{\lambda} \ra \\
        &= \sum_{r=0}^k k! y_1^r y_2^{k-r} \sum_{q=0}^r K((k-q,q),(k-r,r)) \la \chi^{2_k^q},\chi^{\lambda} \ra \text{.}
    \end{align*}
    If $\lambda \neq 2_k^p$ for any $0 \leq p \leq \lfloor k/2 \rfloor$, then the above is $0$. On the other hand, if $\lambda = 2_k^p$ for some $0 \leq p \leq \lfloor k/2 \rfloor$, then the above is equal to
    \[ k! \sum_{r=p}^k y_1^r y_2^{k-r} K((k-p,p),(k-r,r)) \text{.} \]
    Now, observe that a semistandard tableau with shape $(k-p,p)$ and weight $(k-r,r)$ must have $1$s in the first $k-r$ boxes of the first row, and the remaining boxes must be filled with $2$s. If $r > k-p$, then this cannot happen because there would be a column with two $2$s. So the above can be reduced to $k! \sum_{r=p}^{k-p} y_1^r y_2^{k-r}$.
\end{proof}

\subsection{Symmetric function computations}

Continuing from \cref{ssec:sum-weingarten} and applying \cref{prop:sum-crux}, \cref{lem:C22-prop46}, \cref{prop:dimhook}, and \cref{prop:hookcontent}, we have
\begin{align*}
    \bE \sfe_k(Y) &= \frac{\binom{n}{k}}{k!^2} \sum_{p=0}^{\lfloor k/2 \rfloor} \frac{\dim(2_k^p)^2}{\sfs_{2_k^p}(1^n)} \sum_{q=0}^p C_{2_k^p,2_k^q} \frac{\ell(2_k^q)!}{|\Orb(2_k^q)|} \sfm_{2_k^q}(A) k! \sum_{r=p}^{k-p} y_1^r y_2^{k-r} \\
                 &= \sum_{p=0}^{\lfloor k/2 \rfloor} \frac{(n)_k}{(n+1)_p (n)_{k-p}} \left( \sum_{r=p}^{k-p} y_1^r y_2^{k-r} \right) \\
                 &\qquad \sum_{q=0}^p \frac{k-2p+1}{(p-q)! (k-p+1)!} \binom{k-p+1}{q} q! (k-2q)! \sfm_{2_k^q}(A) \text{.}
\end{align*}
The last line simplifies when one transitions to the elementary basis:

\begin{prop}
    \label{prop:SumTransition}
    For $0 \leq p \leq \lfloor k/2 \rfloor$, we have
    \[ \sum_{q=0}^p \frac{(k-2p+1) q! (k-2q)!}{(p-q)! (k-p+1)!} \binom{k-p+1}{q} \sfm_{2_k^q} = \sfe_p \sfe_{k-p} - \sfe_{p-1} \sfe_{k-p+1} \]
    where $\sfe_{-1}(A) = \sfe_{n+1}(A) := 0$.
\end{prop}
\begin{proof}
    This is a straightforward application of the basis transition formula \cref{prop:EMtransition}. On the right-hand side we have
    \begin{align*}
        \sfe_{(k-p,p)} - \sfe_{(k-p+1,p-1)} &= \sum_{0 \leq q \leq p-1} \left( \binom{k-2q}{p-q} - \binom{k-2q}{p-1-q} \right) \sfm_{2_k^q} + \sfm_{2_k^p} \\
                                            &= \sum_{0 \leq q \leq p} \frac{(k-2q)! (k-2p+1)}{(p-q)! (k-p-q+1)!} \sfm_{2_k^q} \text{.}
    \end{align*}
    On the left-hand side, the coefficient of $\sfm_{2_k^q}$ is
    \[ \frac{(k-2p+1) q! (k-2q)!}{(p-q)! (k-p+1)!} \binom{k-p+1}{q} = \frac{(k-2p+1) (k-2q)!}{(p-q)! (k-p-q+1)!} \]
    which matches the right-hand side.
\end{proof}

So we have
\[ \bE \sfe_k(Y) = \sum_{p=0}^{\lfloor k/2 \rfloor} \frac{(n)_k}{(n+1)_p (n)_{k-p}} \left( \sum_{r=p}^{k-p} y_1^r y_2^{k-r} \right) (\sfe_p(A) \sfe_{k-p}(A) - \sfe_{p-1}(A) \sfe_{k-p+1}(A)) \]
which completes the proof of \cref{thmp:TransposeSum}.

\subsection{Quadrature formula}

In this subsection, we will use \cref{thmp:TransposeSum} to prove \cref{thm:TransposeSum}. We have
\begin{align*}
    \Per_2(x-y_1 a_i - y_2 a_j)_{i,j=1}^n &= \sum_{k=0}^n x^{n-k} (-1)^k \sum_{r=0}^k y_1^r y_2^{k-r} \\
                                          &\qquad \sum_{\sigma \in S_n} 2^{\#(\sigma)} \sum_{\substack{I \subseteq [n] \\ |I|=k}} \sum_{\substack{J \subseteq I \\ |J|=r}} \prod_{i \in J \sqcup \sigma(I \setminus J)} a_i \\
                                          &= \sum_{k=0}^n x^{n-k} (-1)^k \sum_{r=0}^k y_1^r y_2^{k-r} \\
                                          &\qquad \sum_{\substack{I,J \subseteq [n] \\ |I|=r,|J|=k-r}} \prod_{i \in I \sqcup J} a_i \sum_{\substack{\sigma \in S_n \\ \sigma(I) \cap J = \emptyset}} 2^{\#(\sigma)}
\end{align*}
by reindexing $(I,J) \mapsto (J,\sigma(I \setminus J))$. To compute the innermost sum, we will use \cref{lem:GeneralizedEwensSum}: we have
\[ \sum_{\substack{\sigma \in S_n \\ \sigma(I) \cap J = \emptyset}} 2^{\#(\sigma)} = \sum_{\substack{K \subseteq [n] \setminus I \\ |K|=k-r}} \sum_{\substack{\sigma \in S_n \\ \sigma^{-1}(J) = K}} 2^{\#(\sigma)} = \sum_{\substack{K \subseteq [n] \setminus I \\ |K|=k-r}} \frac{(k-r+1)! (n-k+r+1)!}{|K \setminus J|+1} \text{.} \]
For the sum over $K$, we have $|K \setminus J| \leq |K|=k-r$ and with $m = |I \cap J|$, we have
\[ |K \setminus J| = |K|-|K \cap J| = |J| - |K \cap J| = |J \setminus K| \geq |I \cap J| = m \text{.} \]
For $m \leq s \leq k-r$, a choice of $K \subseteq [n] \setminus I$ with $|K|=k-r$ and $|K \setminus J| = s$ amounts to a choice of $k-r-s$ elements from $J \setminus I$ (which comprise $K \cap J$) and a choice of $s$ elements from $[n] \setminus (I \cup J)$ (which comprise $K \setminus J$). So
\begin{align*}
    \sum_{\substack{K \subseteq [n] \setminus I \\ |K|=k-r}} \frac{1}{|K \setminus J|+1} &= \sum_{s=m}^{k-r} \sum_{\substack{K \subseteq [n] \setminus I \\ |K|=k-r \\ |K \setminus J| = s}} \frac{1}{s+1} \\
                                                                                         &= \sum_{s-m}^{k-r} \frac{1}{s+1} \binom{k-r-m}{k-r-s} \binom{n-k+m}{s} \\
                                                                                         &= \frac{1}{n-k+m+1} \sum_{s=m}^{k-r} \binom{k-r-m}{k-r-s} \binom{n-k+m+1}{s+1} \\
                                                                                         &= \frac{1}{n-k+m+1} \binom{n-r+1}{k-r+1} \tag{\cite[Table 3]{Gould}, substitute $t = k-r-s$}
\end{align*}
and
\begin{align*}
    \sum_{\substack{\sigma \in S_n \\ \sigma(I) \cap J}} 2^{\#(\sigma)} &= \frac{(k-r+1)! (n-k+r+1)!}{n-k+m+1} \binom{n-r+1}{k-r+1} \\
                                                                        &= \frac{(n-r+1)! (n-k+r+1)!}{(n-k)! (n-k+m+1)} \text{.}
\end{align*}
Now, we have
\begin{align*}
    &\quad \Per_2(x-y_1 a_i - y_2 a_j)_{i,j=1}^n \\
    &= \sum_{k=0}^n x^{n-k} (-1)^k \sum_{r=0}^k y_1^r y_2^{k-r} \frac{(n-r+1)! (n-k+r+1)!}{(n-k)!} \\
    &\qquad \sum_{\substack{I,J \subseteq [n] \\ |I|=r,|J|=k-r}} \frac{\prod_{i \in I \sqcup J} a_i}{n+1-|I \cup J|} \\
    &= \sum_{k=0}^n x^{n-k} (-1)^k \frac{1}{(n-k)!} \sum_{r=0}^k y_1^r y_2^{k-r} (n-r+1)! (n-k+r+1)! \\
    &\qquad \sum_{m=0}^{\min(r,k-r)} \frac{1}{n-k+m+1} \binom{k-2m}{r-m} \sfm_{2_k^m}(A)
\end{align*}
where the factor of $\binom{k-2m}{r-m}$ comes from the choice of which of the $k-2m$ variables with power $1$ appears in $I$ or $J$ (one determines the other). Finally, we have
\begin{align*}
    &\quad \frac{(n-r+1)! (n-k+r+1)!}{n-k+m+1} \binom{k-2m}{r-m} \\
    &= \sum_{p=m}^{\min(r,k-r)} (n-p+1)! (n-k+p)! \left( \binom{k-2m}{p-m} - \binom{k-2m}{p-m-1} \right)
\end{align*}
so
\begin{align*}
    &\quad \Per_2(x-y_1 a_i - y_2 a_j)_{i,j=1}^n \\
    &= \sum_{k=0}^n \frac{x^{n-k} (-1)^k}{(n-k)!} \sum_{r=0}^k y_1^r y_2^{k-r} \sum_{m=0}^{\min(r,k-r)} \sfm_{2_k^m}(A) \\
    &\qquad \sum_{p=m}^{\min(r,k-r)} (n-p+1)! (n-k+p)! \left( \binom{k-2m}{p-m} - \binom{k-2m}{p-m-1} \right) \\
    &= \sum_{k=0}^n \frac{x^{n-k} (-1)^k}{(n-k)!} \sum_{p=0}^{\lfloor k/2 \rfloor} (n-p+1)! (n-k+p)! \sum_{r=p}^{k-p} y_1^r y_2^{k-r} \\
    &\qquad \sum_{m=0}^p \left( \binom{k-2m}{p-m} - \binom{k-2m}{p-m-1} \right) \sfm_{2_k^m}(A)
\end{align*}
and \cref{prop:EMtransition} shows the above is equal to $(n+1)! \cS_n^{y_1,y_2}(p)$.

\section{\texorpdfstring{Expected characteristic polynomial of product}{Product}}
\label{sec:ProductFormula}

Recall from the introduction that for a polynomial $p(x) = \prod_{i=1}^n (x-a_i)$, we define
\[ \cT_n(p) := \frac{1}{(n+1)!} \Per_2(x-a_i a_j)_{i,j=1}^n \text{.} \]
In this section we will prove the second part of \cref{thm:transpose.intro}:

\begin{thm}
    \label{thm:TransposeMult}
    Let $p$ be a monic polynomial of degree $n$ and write $p(x) = c_x(A)$ with $A = \diag(a_1,\ldots,a_n)$. Then
    \[ \bE c_x((UAU^*)(UAU^*)^T) = \cT_n(p) \]
    where $U$ is a Haar random $n \times n$ unitary matrix.
\end{thm}

\begin{rem}
    Similar to \cref{rem:SumPolar}, using our formula for the expected characteristic polynomial in \cref{thm:TransposeMult}, we can write $\cT_n(p)$ in terms of derivatives and polar derivatives of $p$,  
    \[ \cT_n(p) = p \boxtimes_n p + \frac{1}{n+1} (D_0 p \boxtimes_n xp' - xD_0p \boxtimes_n p') \]
    where $D_0 p(x) := np(x) - xp'(x)$.
\end{rem}

As in the last section, we will prove \cref{thm:TransposeMult} by working with coefficients and then relating them back to the $2$-permanent:

\begin{thmp}{thm:TransposeMult}
    \label{thmp:TransposeMult}
    We have
    \[ \bE \sfe_k((UAU^*) (UAU^*)^T) = \frac{(k+1)!}{(n+1)_k} (\sfe_k(p)^2 - \sfe_{k-1}(p) \sfe_{k+1}(p)) \]
    for $0 \leq k \leq n$.
\end{thmp}

\subsection{Application of Weingarten calculus}
\label{ssec:product-weingarten}

Let $Y := (UAU^*)(UAU^*)^T$. We have
\[ \sfe_k(Y) = \sum_{\substack{S \subseteq [n] \\ |S|=k}} \det(Y(S,S)) \]
and the $(i,j)$-th entry of $Y$ is $\sum_{p,q,r=1}^n u_{ip} a_p \overline{u_{qp}} \overline{u_{qr}} a_r u_{jr}$ so for each $S$, the summand is
\begin{align*}
    \det(Y(S,S)) &= \sum_{\sigma \in \Sym(S)} \sgn(\sigma) \prod_{i \in S} \left( \sum_{p,q,r=1}^n u_{ip} a_p \overline{u_{qp}} \overline{u_{qr}} a_r u_{\sigma(i) r} \right) \\
                 &= \sum_{\sigma \in \Sym(S)} \sgn(\sigma) \sum_{\bfp,\bfq,\bfr : S \to [n]} \left( \prod_{i \in S} a_{\bfp(i)} a_{\bfr(i)} \right) \\
                 &\qquad \prod_{i \in S} u_{i \bfp(i)} u_{\sigma(i) \bfr(i)} \overline{u_{\bfq(i) \bfp(i)}} \overline{u_{\bfq(i) \bfr(i)}} \text{.}
\end{align*}
So we have
\begin{align*}
    \bE \sfe_k(Y) &= \sum_{\substack{S \subseteq [n] \\ |S|=k}} \sum_{\bfp,\bfr : S \to [n]} \left( \prod_{i \in S} a_{\bfp(i)} a_{\bfr(i)} \right) \\
                    &\qquad \sum_{\sigma \in \Sym(S)} \sgn(\sigma) \sum_{\bfq : S \to [n]} \bE \left( \prod_{i \in S} u_{i \bfp(i)} u_{\sigma(i) \bfr(i)} \overline{u_{\bfq(i) \bfp(i)}} \overline{u_{\bfq(i) \bfr(i)}} \right) \\
                    &= \binom{n}{k} \sum_{\bfp,\bfr : [k] \to [n]} \left( \prod_{i=1}^k a_{\bfp(i)} a_{\bfr(i)} \right) \\
                    &\qquad \sum_{\sigma \in S_k} \sgn(\sigma) \sum_{\bfq : [k] \to [n]} \bE \left( \prod_{i=1}^k u_{i \bfp(i)} u_{\sigma(i) \bfr(i)} \overline{u_{\bfq(i) \bfp(i)}} \overline{u_{\bfq(i) \bfr(i)}} \right)
\end{align*}
the second equality due to the invariance of Haar measure on $\cU_n$.

\begin{nota}
    Let us make the following notation, as input for \cref{thm:Weingarten}:
    \begin{itemize}
        \item for $\sigma \in S_k$, write $\bfi_{\sigma} := (1,\sigma(1),\ldots,k,\sigma(k))$;
        \item for $\bfq : [k] \to [n]$, write $\wtilde{\bfq} := (\bfq(1),\bfq(1),\ldots,\bfq(k),\bfq(k))$;
        \item for $\bfp,\bfr : [k] \to [n]$, write $\bfj_{\bfp,\bfr} := (\bfp(1),\bfr(1),\ldots,\bfp(k),\bfr(k))$.
    \end{itemize}
\end{nota}

Now, by applying Weingarten calculus, we obtain
\begin{align*}
    \bE \sfe_k(Y) &= \binom{n}{k} \sum_{\bfp,\bfr : [k] \to [n]} \left( \prod_{i=1}^k a_{\bfp(i) \bfr(i)} \right) \\
                    &\qquad \sum_{\sigma \in S_k} \sgn(\sigma) \sum_{\bfq : [k] \to [n]} \sum_{\substack{\alpha,\beta \in S_{2k} \\ \bfi_{\sigma} = \wtilde{\bfq} \circ \alpha \\ \bfj_{\bfp,\bfr} = \bfj_{\bfp,\bfr} \circ \beta}} \Wg_{2k,n}(\alpha^{-1} \beta) \tag{\cref{thm:Weingarten}} \\
                    &= \frac{\binom{n}{k}}{(2k)!^2} \sum_{\substack{\lambda \in \bY_{2k} \\ \ell(\lambda) \leq n}} \frac{\dim(\lambda)^2}{\sfs_{\lambda}(1^n)} \sum_{\bfp,\bfr : [k] \to [n]} \left( \prod_{i=1}^k a_{\bfp(i)} a_{\bfr(i)} \right) \\
                    &\qquad \sum_{\sigma \in S_k} \sgn(\sigma) \sum_{\bfq : [k] \to [n]} \sum_{\substack{\alpha,\beta \in S_{2k} \\ \bfi_{\sigma} = \wtilde{\bfq} \circ \alpha \\ \beta \leq \ker(\bfj_{\bfp,\bfr})}} \chi^{\lambda}(\alpha^{-1} \beta) \text{.}
\end{align*}
Since the last line only depends on $\bfp$ and $\bfr$ through $\ker(\bfj_{\bfp,\bfr})$, we can split the sum accordingly: the above is equal to
\begin{align}
    &\quad \frac{\binom{n}{k}}{(2k)!^2} \sum_{\substack{\lambda \in \bY_{2k} \\ \ell(\lambda) \leq n}} \frac{\dim(\lambda)^2}{\sfs_{\lambda}(1^n)} \sum_{\pi \in P(2k)} \left( \sum_{\substack{\bfp,\bfr : [k] \to [n] \\ \ker(\bfj_{\bfp,\bfr}) = \pi}} \prod_{i=1}^k a_{\bfp(i)} a_{\bfr(i)} \right) \label{eq:prsum-unprocessed} \\
    &\qquad \sum_{\sigma \in S_k} \sgn(\sigma) \sum_{\bfq : [k] \to [n]} \sum_{\substack{\alpha,\beta \in S_{2k} \\ \bfi_{\sigma} = \wtilde{\bfq} \circ \alpha \\ \beta \leq \pi}} \chi^{\lambda}(\alpha^{-1} \beta) \nonumber \text{.}
\end{align}
By \cref{lem:C22-lem44}, the bracketed portion of \eqref{eq:prsum-unprocessed} only depends on $\pi$ through $t(\pi)$, so we can split it further as
\begin{align*}
    &\quad \frac{\binom{n}{k}}{(2k)!^2} \sum_{\substack{\lambda \in \bY_{2k} \\ \ell(\lambda) \leq n}} \frac{\dim(\lambda)^2}{\sfs_{\lambda}(1^n)} \sum_{\mu \in \bY_{2k}} \frac{\ell(\mu)!}{|\Orb(\mu)|} \sfm_{\mu}(A) \\
    &\qquad \sum_{\sigma \in S_k} \sgn(\sigma) \sum_{\bfq : [k] \to [n]} \sum_{\substack{\pi \in P(2k) \\ t(\pi) = \mu}} \sum_{\substack{\alpha,\beta \in S_{2k} \\ \bfi_{\sigma} = \wtilde{\bfq} \circ \alpha \\ \beta \leq \pi}} \chi^{\lambda}(\alpha^{-1} \beta) \text{.}
\end{align*}
Using \cref{lem:C22-prop46}, we obtain
\begin{align}
    \bE \sfe_k(Y) &= \frac{\binom{n}{k}}{(2k)!^2} \sum_{\substack{\lambda \in \bY_{2k} \\ \ell(\lambda) \leq n}} \frac{\dim(\lambda)^2}{\sfs_{\lambda}(1^n)} \sum_{\mu \in \bY_{2k}} C_{\lambda,\mu} \frac{\ell(\mu)!}{|\Orb(\mu)|} \sfm_{\mu}(A) \nonumber \\
                    &\qquad \sum_{\sigma \in S_k} \sgn(\sigma) \sum_{\bfq : [k] \to [n]} \sum_{\substack{\alpha \in S_{2k} \\ \bfi_{\sigma} = \wtilde{\bfq} \circ \alpha}} \chi^{\lambda}(\alpha^{-1}) \nonumber \\
                    &= \frac{\binom{n}{k}}{(2k)!^2} \sum_{\substack{\lambda \in \bY_{2k} \\ \ell(\lambda) \leq n}} \frac{\dim(\lambda)^2}{\sfs_{\lambda}(1^n)} \sum_{\mu \in \bY_{2k}} C_{\lambda,\mu} \frac{\ell(\mu)!}{|\Orb(\mu)|} \sfm_{\mu}(A) \nonumber \\
                    &\qquad \sum_{\sigma \in S_k} \sgn(\sigma) \sum_{\bfq \in S_k} \sum_{\substack{\alpha \in S_{2k} \\ \bfi_{\sigma} = \wtilde{\bfq} \circ \alpha}} \chi^{\lambda}(\alpha) \label{eq:product-toprocess}
\end{align}
with the following simplifications in the last equality: $\bfi_{\sigma} = \wtilde{\bfq} \circ \alpha$ forces $\bfq$ to be injective with range $[k]$, so $\bfq \in S_k$, and $\alpha^{-1}$ is conjugate to $\alpha$ so $\chi^{\lambda}(\alpha^{-1}) = \chi^{\lambda}(\alpha)$.

\subsection{Gelfand pair \texorpdfstring{$(S_{2k},H_k)$}{(S2k,Hk)}}

In this section we will compute the expression \eqref{eq:product-toprocess}:

\begin{prop}
    \label{prop:product-crux}
    For $\lambda \in \bY_{2k}$, we have
    \[ \sum_{\sigma \in S_k} \sgn(\sigma) \sum_{\bfq \in S_k} \sum_{\substack{\alpha \in S_{2k} \\ \bfi_{\sigma} = \wtilde{\bfq} \circ \alpha}} \chi^{\lambda}(\alpha) = \begin{cases}
        k! (k+1)! & \text{if } \lambda = 2_{2k}^k \\
        0 & \text{otherwise}
    \end{cases} \text{.} \]
\end{prop}

The key structure of the sum is the constraint $\bfi_{\sigma} = \wtilde{\bfq} \circ \alpha$, which actually specifies cosets of a special subgroup of $S_{2k}$, called the \emph{hyperoctahedral} group. We will use \cite[Section VII.2]{Macdonald-book} as our reference for the theory surrounding the pair $(S_{2k},H_k)$, and all of the following theory can be found there.

\begin{nota}
    Let $H_k$ be the centralizer subgroup of $(1,2) \cdots (2k-1,2k)$ in $S_{2k}$. It has $|H_k| = 2^k k!$ and it is called the \emph{hyperoctahedral group}. The key property of this subgroup is that $(S_{2k},H_k)$ is a \emph{Gelfand pair}, in the sense that $\Ind_{H_k}^{S_{2k}}(\triv)$ is multiplicity-free. Specifically, we have
    \[ \Ind_{H_k}^{S_{2k}}(\triv) = \bigoplus_{\mu \in \bY_k} V^{2\mu} \text{.} \]
    For $\mu \in \bY_k$, define a function $\omega^{\mu} : S_{2k} \to \bC$ by
    \[ \omega^{\mu}(\rho) = \frac{1}{|H_k|} \sum_{\alpha \in H_k} \chi^{2\mu}(\rho \alpha) \]
    for $\rho \in S_{2k}$. This is called the \emph{zonal spherical function} of $(S_{2k},H_k)$ labeled by $\mu$.

    For $\rho \in S_{2k}$, let $\Gamma(\rho)$ be the graph with vertex set $[2k]$ and edges $(2i-1,2i)$ and $(\rho(2i-1),\rho(2i))$ for $i \in [k]$. The connected components of $\Gamma(\rho)$ have even sizes; let $\Xi(\rho) \in \bY_k$ be the partition formed by dividing them by $2$. This partition $\Xi(\rho)$ is called the \emph{coset type} of $\rho$, and for $\sigma,\tau \in S_{2k}$, we have $\tau \in H_k \sigma H_k$ if and only if $\Xi(\sigma) = \Xi(\tau)$.
\end{nota}

\begin{lem}[Properties of zonal spherical functions]
    \label{lem:zsf-properties}
    The zonal spherical functions have the following properties:
    \begin{enumerate}
        \item for $\mu \in \bY_k$, the function $\omega^{\mu}$ is constant on the double cosets of $H_k$ in $S_{2k}$;
        \item if $\lambda \in \bY_{2k}$ and $\lambda \neq 2\mu$ for any $\mu \in \bY_k$, then $\sum_{\alpha \in H_k} \chi^{\lambda}(\rho \alpha) = 0$ for all $\rho \in S_{2k}$;
        \item for $\rho \in S_{2k}$, we have $\omega^{1^k}(\rho) = \left( -\frac{1}{2} \right)^{k-\ell(\Xi(\rho))}$.
    \end{enumerate}
\end{lem}

Now let us connect this theory to our problem in \cref{prop:product-crux}:

\begin{lem}
    \label{lem:isig-hyper}
    For $\sigma \in S_k$, define a permutation $\rho_{\sigma} \in S_{2k}$ by $\rho_{\sigma}(2i-1) = 2i-1$ and $\rho_{\sigma}(2i) = 2\sigma(i)$ for $i \in [k]$. Then
    \begin{enumerate}
        \item $\bfi_{\sigma} = \bfi_e \circ \rho_{\sigma}$;
        \item $H_k \rho_{\sigma} = \bigsqcup_{\bfq \in S_k} \{ \alpha \in S_{2k} : \bfi_{\sigma} = \wtilde{\bfq} \circ \alpha \}$;
        \item $\Xi(\rho_{\sigma}) = t(\sigma)$.
    \end{enumerate}
\end{lem}
\begin{proof}
    To prove (1), compute
    \[ \bfi_{\sigma}(2i-1) = i = \bfi_e(2i-1) = (\bfi_e \circ \rho_{\sigma})(2i-1) \]
    and
    \[ \bfi_{\sigma}(2i) = \sigma(i) = \bfi_e(2\sigma(i)) = (\bfi_e \circ \rho_{\sigma})(2i) \text{.} \]
    For (2), first observe that $H_k = \bigsqcup_{\bfq \in S_k} \{ \alpha \in S_{2k} : \bfi_e = \wtilde{\bfq} \circ \alpha \}$; to see this, recall that $\alpha \in H_k$ if and only if $\alpha$ commutes with $(1,2) \cdots (2k-1,2k)$, i.e.
    \[ (1,2) \cdots (2k-1,2k) = \prod_{i=1}^k (\alpha^{-1}(2i-1),\alpha^{-1}(2i)) \text{.} \]
    This is equivalent to the existence of a unique $\bfq \in S_k$ such that
    \[ (\alpha^{-1}(2i-1),\alpha^{-1}(2i)) = (2\bfq(i)-1,2\bfq(i)) \]
    for all $1 \leq i \leq k$, which amounts to the condition $\bfi_e \circ \alpha^{-1} = \wtilde{\bfq}$, or equivalently $\bfi_e = \wtilde{\bfq} \circ \alpha$. Then, it is easy to derive
    \begin{align*}
        H_k \rho_{\sigma} &= \bigsqcup_{\bfq \in S_k} \{ \alpha \rho_{\sigma} : \bfi_e = \wtilde{\bfq} \circ \alpha \} \\
                          &= \bigsqcup_{\bfq \in S_k} \{ \alpha \in S_{2k} : \bfi_e = \wtilde{\bfq} \circ \alpha \rho_{\sigma}^{-1} \} \\
                          &= \bigsqcup_{\bfq \in S_k} \{ \alpha \in S_{2k} : \bfi_e \circ \rho_{\sigma} = \wtilde{\bfq} \circ \alpha \} \\
                          &= \bigsqcup_{\bfq \in S_k} \{ \alpha \in S_{2k} : \bfi_{\sigma} = \wtilde{\bfq} \circ \alpha \} \text{.}
    \end{align*}
    For (3), it suffices to construct a bijection $f$ between the cycles of $\sigma$ and the connected components of $\Gamma(\rho_{\sigma})$, which has $|f(c)| = 2|c|$ for each cycle $c$ of $\sigma$. For $c = (i_1,\ldots,i_l)$, let $f(c) = \{ 2i_1-1,2i_1,\ldots,2i_l-1,2i_l \}$. All of the elements of $f(c)$ can be connected by the following closed path in $\Gamma(\rho_{\sigma})$:
    \[ 2i_1 \to 2i_1-1 \to 2i_2 \to 2i_2-1 \to \cdots \to 2i_l \to 2i_l-1 \to 2i_1 \text{.} \]
    Since $\Gamma(\rho_{\sigma})$ is $2$-regular by definition, this covers an entire connected component. $f$ is clearly injective, and to see $f$ is surjective, let $C$ be a connected component of $\Gamma(\rho_{\sigma})$. There is some $1 \leq i \leq k$ such that $2i \in C$, so let $c$ be the cycle of $\sigma$ which contains $i$. Then $2i \in C \cap f(c)$, so $C = f(c)$ because distinct connected components are disjoint.
\end{proof}

\begin{lem}
    \label{lem:product-symfn}
    Let $\lambda \in \bY_{2k}$. If $\lambda$ is of the form $2\mu$ for some $\mu \in \bY_k$, then
    \[ \sum_{\sigma \in S_k} \sgn(\sigma) \sum_{\bfq \in S_k} \sum_{\substack{\alpha \in S_{2k} \\ \bfi_{\sigma} = \wtilde{\bfq} \circ \alpha}} \chi^{\lambda}(\alpha) = |H_k| \sum_{\nu \in \bY_k} \frac{k!}{z_{\nu}} \chi_{\nu}^{1^k} \omega_{\nu}^{\mu} \]
    where
    \begin{itemize}
        \item $\chi_{\nu}^{1^k}$ is the value of $\chi^{1^k}$ on any permutation with cycle type $\nu$, and
        \item $\omega_{\nu}^{\mu}$ is the value of $\omega^{\mu}$ on any permutation with coset type $\nu$.
    \end{itemize}
    If $\lambda$ is not of this form, then $\sum_{\sigma \in S_k} \sgn(\sigma) \sum_{\bfq \in S_k} \sum_{\substack{\alpha \in S_{2k} \\ \bfi_{\sigma} = \wtilde{\bfq} \circ \alpha}} \chi^{\lambda}(\alpha) = 0$.
\end{lem}
\begin{proof}
    By (2) in \cref{lem:isig-hyper} we have
    \begin{align*}
        \sum_{\sigma \in S_k} \sgn(\sigma) \sum_{\bfq \in S_k} \sum_{\substack{\alpha \in S_{2k} \\ \bfi_{\sigma} = \wtilde{\bfq} \circ \alpha}} \chi^{\lambda}(\alpha) &= \sum_{\sigma \in S_k} \chi^{1^k}(\sigma) \sum_{\alpha \in H_k \rho_{\sigma}} \chi^{\lambda}(\alpha) \\
                                                                                                                                                                        &= \sum_{\sigma \in S_k} \chi^{1^k}(\sigma) \sum_{\alpha \in H_k} \chi^{\lambda}(\rho_{\sigma} \alpha) \text{.}
    \end{align*}
    If $\lambda$ is not of the form $2\mu$ for any $\mu \in \bY_k$, then (2) in \cref{lem:zsf-properties} shows that the expression above is $0$. So assume $\lambda = 2\mu$ for some $\mu \in \bY_k$. Then, the last line above is equal to $\sum_{\sigma \in S_k} \chi^{1^k}(\sigma) |H_k| \omega^{\mu}(\rho_{\sigma})$ and since $\sigma$ has cycle type $\mu$ exactly when $\rho_{\sigma}$ has coset type $\mu$, by (3) in \cref{lem:isig-hyper}, the above is equal to
    \[ |H_k| \sum_{\nu \in \bY_k} | \{ \sigma \in S_k : t(\sigma) = \nu \} | \chi_{\nu}^{1^k} \omega_{\nu}^{\mu} = |H_k| \sum_{\nu \in \bY_k} \frac{k!}{z_{\nu}} \chi_{\nu}^{1^k} \omega_{\nu}^{\mu} \]
    hence the claim.
\end{proof}

To complete the proof of \cref{prop:product-crux}, we will use a special family of symmetric functions described in \cite[Example VII.2.7]{Macdonald-book}.

\begin{nota}
    For $\mu \in \bY_k$, let $\sfZ_{\mu}' := |H_k| \sum_{\nu \in \bY_k} z_{\nu}^{-1} \chi_{\nu}^{1^k} \omega_{\nu}^{\mu^T} \sfp_{\nu}$ where $\sfp_{\nu}$ is the power-sum symmetric function labeled by $\nu$. There is a modified inner product on symmetric functions defined by $(\sfp_{\nu},\sfp_{\xi})' := \delta_{\nu=\xi} 2^{-\ell(\nu)} z_{\nu}$ for $\nu,\xi \in \bY_k$.
\end{nota}

\begin{lem}
    \label{lem:product-orthogonal}
    For $\mu \in \bY_k$, we have
    \[ \sum_{\nu \in \bY_k} z_{\nu}^{-1} \chi_{\nu}^{1^k} \omega_{\nu}^{\mu} = \frac{2^k}{|H_k|^2} (\sfZ_{(k)}',\sfZ_{\mu^T}')' \text{.} \]
\end{lem}
\begin{proof}
    On the right-hand side, we have
    \begin{align*}
        (\sfZ_{(k)}',\sfZ_{\mu^T}')' &= \left( |H_k| \sum_{\nu \in \bY_k} z_{\nu}^{-1} \chi_{\nu}^{1^k} \omega_{\nu}^{1^k} \sfp_{\nu},|H_k| \sum_{\xi \in \bY_k} z_{\xi}^{-1} \chi_{\xi}^{1^k} \omega_{\xi}^{\mu} \sfp_{\xi} \right)' \\
                                     &= |H_k|^2 \sum_{\nu,\xi \in \bY_k} z_{\nu}^{-1} z_{\xi}^{-1} \chi_{\nu}^{1^k} \chi_{\xi}^{1^k} \omega_{\nu}^{1^k} \omega_{\xi}^{\mu} (\sfp_{\nu},\sfp_{\xi})' \\
                                     &= |H_k|^2 \sum_{\nu \in \bY_k} z_{\nu}^{-2} (\chi_{\nu}^{1^k})^2 \omega_{\nu}^{1^k} \omega_{\nu}^{\mu} 2^{-\ell(\nu)} z_{\nu} \\
                                     &= |H_k|^2 \sum_{\nu \in \bY_k} z_{\nu}^{-1} \left( -\frac{1}{2} \right)^{k-\ell(\nu)} 2^{-\ell(\nu)} \omega_{\nu}^{\mu} \tag{(3) in \cref{lem:zsf-properties}} \\
                                     &= \frac{|H_k|^2}{2^k} \sum_{\nu \in \bY_k} z_{\nu}^{-1} \chi_{\nu}^{1^k} \omega_{\nu}^{\mu}
    \end{align*}
    so the claim follows by rearranging the scalar multiples.
\end{proof}

\begin{lem}[{\cite[Example VII.2.7a]{Macdonald-book}}]
    \label{lem:macdonald7a}
    For $\nu,\xi \in \bY_k$, we have
    \[ (\sfZ_{\nu}',\sfZ_{\xi}')' = h(2\nu^T) \delta_{\nu=\xi} \]
    where $h$ denotes the product of hook-lengths.
\end{lem}

\begin{proof}[Proof of \cref{prop:product-crux}]
    First, if $\lambda$ is not of the form $2\mu$ for any $\mu \in \bY_k$, we already know that the left-hand side is $0$. So from now on, assume $\lambda = 2\mu$ for some $\mu \in \bY_k$. By \cref{lem:product-symfn}, \cref{lem:product-orthogonal}, and \cref{lem:macdonald7a} we have
    \begin{align*}
        \sum_{\sigma \in S_k} \sgn(\sigma) \sum_{\bfq \in S_k} \sum_{\substack{\alpha \in S_{2k} \\ \bfi_{\sigma} = \wtilde{\bfq} \circ \alpha}} \chi^{\lambda}(\alpha) &= k! |H_k| \sum_{\nu \in \bY_k} z_{\nu}^{-1} \chi_{\nu}^{1^k} \omega_{\nu}^{\mu} \\
                                                                                                                                                                        &= \frac{2^k k! |H_k|}{|H_k|^2} (\sfZ_{(k)}',\sfZ_{\mu^T}')' \\
                                                                                                                                                                        &= h(2 \cdot 1^k) \delta_{\mu=1^k}
    \end{align*}
    and $h(2 \cdot 1^k) = k! (k+1)!$ by a direct count.
\end{proof}

\subsection{Symmetric function computations}

Continuing from \cref{ssec:product-weingarten} and applying \cref{prop:product-crux}, we have
\begin{align*}
    \bE \sfe_k(Y) &= \frac{\binom{n}{k}}{(2k)!^2} \sum_{\substack{\lambda \in \bY_{2k} \\ \ell(\lambda) \leq n}} \frac{\dim(\lambda)^2}{\sfs_{\lambda}(1^n)} \sum_{\mu \in \bY_{2k}} C_{\lambda,\mu} \frac{\ell(\mu)!}{|\Orb(\mu)|} \sfm_{\mu}(A) \\
                    &\qquad \sum_{\sigma \in S_k} \sgn(\sigma) \sum_{\bfq \in S_k} \sum_{\substack{\alpha \in S_{2k} \\ \bfi_{\sigma} = \wtilde{\bfq} \circ \alpha}} \chi^{\lambda}(\alpha) \\
                    &= \frac{\binom{n}{k} k! (k+1)!}{(2k)!^2} \frac{\dim(2_{2k}^k)^2}{\sfs_{2_{2k}^k}(1^n)} \sum_{\mu \in \bY_{2k}} C_{2_{2k}^k,\mu} \frac{\ell(\mu)!}{|\Orb(\mu)|} \sfm_{\mu}(A) \text{.}
\end{align*}
By \cref{prop:dimhook}, \cref{prop:hookcontent}, and \cref{lem:C22-prop46} this can be written as
\[ \bE \sfe_k(Y) = \frac{1}{(n+1)_k} \sum_{p=0}^k \frac{p! (2k-2p)!}{(k-p)!} \binom{k+1}{p} \sfm_{2_{2k}^p}(A) \text{.} \]

\begin{prop}
    \label{prop:ProductTransition}
    We have
    \[ \sum_{p=0}^k \frac{p! (2k-2p)!}{(k-p)!} \binom{k+1}{p} \sfm_{2_{2k}^p}(A) = (k+1)! (\sfe_k(A)^2 - \sfe_{k-1}(A) \sfe_{k+1}(A)) \]
    where $\sfe_{-1}(A) = \sfe_{n+1}(A) := 0$.
\end{prop}
\begin{proof}
    This is an easy consequence of \cref{prop:EMtransition}, similar the proof of \cref{prop:SumTransition}.
\end{proof}

With \cref{prop:ProductTransition}, the proof of \cref{thmp:TransposeMult} is complete.

\subsection{Quadrature formula}

Finally, let us prove \cref{thm:TransposeMult} using \cref{thmp:TransposeMult}. For each $\sigma \in S_n$, we have
\[ \prod_{i=1}^n (x-a_i a_{\sigma(i)}) = \sum_{I \subseteq [n]} x^{n-|I|} (-1)^{|I|} \prod_{i \in I} a_i a_{\sigma(i)} \]
so
\begin{align*}
    \Per_2(x-a_i a_j)_{i,j=1}^n &= \sum_{\sigma \in S_n} 2^{\#(\sigma)} \sum_{I \subseteq [n]} x^{n-|I|} (-1)^{|I|} \prod_{i \in I} a_i a_{\sigma(i)} \\
                                            &= \sum_{\substack{I,J \subseteq [n] \\ |I|=|J|}} x^{n-|I|} (-1)^{|I|} \prod_{i \in I \sqcup J} a_i \sum_{\substack{\sigma \in S_n \\ \sigma(I) = J}} 2^{\#(\sigma)} \\
                                            &= \sum_{k=0}^n x^{n-k} (-1)^k (k+1)! (n-k+1)! \sum_{\substack{I,J \subseteq [n] \\ |I|=|J|=k}} \frac{\prod_{i \in I \sqcup J} a_i}{|I \setminus J|+1} \tag{\cref{lem:GeneralizedEwensSum}} \text{.}
\end{align*}
Now, break up the inner sum according to $m = |I \cap J|$:
\begin{align*}
    \sum_{\substack{I,J \subseteq [n] \\ |I|=|J|=k}} \frac{1}{|I \setminus J| + 1} \prod_{i \in I \sqcup J} a_i &= \sum_{m=0}^k \frac{1}{k-m+1} \sum_{\substack{I,J \subseteq [n] \\ |I|=|J|=k \\ |I \cap J|=m}} \prod_{i \in I \sqcup J} a_i \\
                                                                                                                      &= \sum_{m=0}^k \frac{1}{k-m+1} \binom{2k-2m}{k-m} \sfm_{2_{2k}^m}(p) \\
                                                                                                                      &= \sfe_k(p)^2 - \sfe_{k-1}(p) \sfe_{k+1}(p) \tag{\cref{prop:ProductTransition}} \text{.}
\end{align*}
This shows that
\[ \sfe_k(\cT_n(p)) = \frac{(k+1)!}{(n+1)_k} (\sfe_k(p)^2 - \sfe_{k-1}(p) \sfe_{k+1}(p)) \]
so $\cT_n(p) = \bE c_x((UAU^*) (UAU^*)^T)$.

\section{Real stability of \texorpdfstring{$2$}{2}-permanent}
\label{sec:Stability}

Recall that a polynomial $P \in \bR[z_1,\ldots,z_n]$ is said to be \emph{real stable} if
\[ P(z_1,\ldots,z_n) \neq 0 \]
whenever $z_1,\ldots,z_n \in \bH^+$. The goal of this section is to prove \cref{thm:PermanentStable.intro}, namely that the polynomial $\Per_2(z_i+z_j)_{i,j=1}^n$ is real stable in $z_1,\dots,z_n$. The proof uses standard tools from real stability theory, including the fact that coefficient extraction and taking limits are operations that preserve real stability. However, it requires several technical steps. To ease the presentation we first provide the main ingredients (Propositions \ref{prop:step1}, \ref{prop:step2} and \ref{prop:step3}) without proof, and use them to give a concise proof of \cref{thm:PermanentStable.intro}. In the remainder of the section we prove Propositions \ref{prop:step1}, \ref{prop:step2} and \ref{prop:step3}.

Throughout this section we use some auxiliary polynomials in $z = (z_1,\dots,z_m)$:

\begin{nota}
    \label{nota:Pm}
    For $\beta \in \bR$ and $m \in \bZ_{\geq 0}$, define
    \[ P_{m,\beta}(z) := \sum_{j=0}^m \frac{(m-2j)^2+\beta}{\binom{m}{j}} \sfe_j(z) \sfe_{m-j}(z) \text{.} \]
\end{nota}

The three main ingredients are enumerated in the following propositions:

\begin{prop}
    \label{prop:step1}
    We have
    \[ \Per_2(z_i+z_j)_{i,j=1}^n = \frac{n!}{2} P_{n,n+2}(z_1,\ldots,z_n) \]
    for all $n \geq 1$.
\end{prop}

\begin{prop}
    \label{prop:step2}
    For all $n \geq 1$, we have
    \[ P_{n,n+2}(z_1,\ldots,z_n) = \lim_{\substack{m \to \infty \\ m \text{ odd}}} \tfrac{(n+1)(n+2)(n+3)}{(m+1)(m+2)(m+3)} [z_{n+1} \cdots z_m] P_{m,-1}(z_1,\ldots,z_m) \]
    uniformly on compact sets.
\end{prop}

\begin{prop}
    \label{prop:step3}
    For all odd $m \geq 3$, the polynomial $P_{m,-1}(z_1,\ldots,z_m)$ is real stable.
\end{prop}

\begin{proof}[Proof of \cref{thm:PermanentStable.intro}]
    \cref{prop:step3} asserts that $P_{m,-1}(z)$ is real stable for all odd $m \geq 3$. Extracting a coefficient of degree one is differentiation followed by specialization to zero. Both operations preserve real stability by \cite[Lemma 2.4]{Wagner2011}, so
    \[ \tfrac{(n+1)(n+2)(n+3)}{(m+1)(m+2)(m+3)} [z_{n+1} \cdots z_m] P_{m,-1}(z_1,\ldots,z_m) \]
    is real stable. Taking limits, by \cref{prop:step2} and the Hurwitz theorem (see \cite[Section 2]{Wagner2011}), $P_{n,n+2}(z_1,\ldots,z_n)$ is real stable. By \cref{prop:step1}, this polynomial is just a scalar multiple of $\Per_2(z_i+z_j)_{i,j=1}^n$ and the conclusion follows.
\end{proof}

\subsection{Ingredient 1. Rewriting the permanent}

\begin{proof}[Proof of \cref{prop:step1}]
    Consider the matrix $A(x,y) := (xz_i+yz_j)_{i,j}$, let $T := \diag(t_1,\dots,t_n)$, and define $S_j=\sum_{k=0}^n t_k z_k^j$. Recall from \cite{V88} that for an $n \times n$ matrix $B$, the $\alpha$-permanent can be written as
    \begin{equation}
        \label{eq:Per2det}
        \Per_\alpha(B) = [t_1 \cdots t_n] \det(I-TB)^{-\alpha} \text{.}
    \end{equation} 
    We will use this formula with $B=A(x,y)$. First notice that
    \begin{align*}
        \det(I-TA(x,y))&= \det(I-T(x\bfz \bfone^T + y\bfone \bfz^T)) \\
                       &=  \det \left( I - \begin{pmatrix} xT\bfz & yT \bfone \end{pmatrix} \begin{pmatrix} \bfone^T \\ \bfz^T \end{pmatrix} \right)\\
                       &=  \det \left( I - \begin{pmatrix} \bfone^T \\ \bfz^T \end{pmatrix} \begin{pmatrix} xT\bfz & yT\bfone \end{pmatrix} \right) \tag{\cite[Exercise 1.3.P28]{HJ-book}} \\
                       &= \det \begin{pmatrix}
                           1 - x\sum_{i=1}^n t_i z_i & -y\sum_{i=1}^n t_i \\
                           -x\sum_{i=1}^n t_i z_i^2 & 1 -y\sum_{i=1}^n t_i z_i
                       \end{pmatrix} \\
                       &=1-(x+y)S_1+xy(S_1^2-S_0S_2) \text{.}
    \end{align*}
    With $G(x,y):=\det(I-TA(x,y))^{-1}$, \eqref{eq:Per2det} yields 
    \[ [t_1\dots t_n]G=\Per(A(x,y)) \text{ and } [t_1\dots t_n]G^2=\Per_2(A(x,y)) \text{.} \]
    Now, notice that
    \[ x\partial_x G(x,y)= [xS_1-xy(S_1^2-S_0S_2)]G(x,y) \]
    and
    \[ y\partial_y G(x,y)= [yS_1-xy(S_1^2-S_0S_2)]G(x,y) \text{,} \]
    so 
    \[ \left. (x\partial_x-y\partial_y)^2 G(x,y) \right|_{x=y=1}=2S_1 G(1,1)^2 \]
    and 
    \[ \left. (x\partial_x+y\partial_y) G(x,y) \right|_{x=y=1} =(2S_1+2S_0S_2-S_1^2)G(1,1)^2 \text{.} \]
    Putting this together, we get
    \begin{align*}
        &\quad \left. [(x\partial_x-y\partial_y)^2+(x\partial_x+y\partial_y)+2] G(x,y) \right|_{x=y=1} \\
        &=(2S_1+2S_0S_2-2S_1^2 +2S_1+2(1-2S_1+S_1^2-S_0S_2) G(1,1)^2 \\
        &= 2 G(1,1)^2 \text{.}
    \end{align*}
    Thus, looking at the coefficient of $t_1\cdots t_n$, we have
    \[ [t_1\cdots t_n]G(x,y)=\Per A(x,y)=\sum_{k=0}^n k!(n-k)!e_k(z)e_{n-k}(z)x^ky^{n-k} \text{,} \]
    so
    \begin{align*}
        &[t_1\cdots t_n]\left([(x\partial_x-y\partial_y)^2+(x\partial_x+y\partial_y)+2] G(x,y)\right) \\
        &=((x\partial_x-y\partial_y)^2+(x\partial_x+y\partial_y)+2) [t_1\cdots t_n]G(x,y) \\
        &=\sum_{k=0}^n k!(n-k)!\sfe_k(z)\sfe_{n-k}(z)\big((k-(n-k))^2+k+(n-k)+2\big)x^ky^{n-k} \text{.}
    \end{align*}
    When evaluating $x=y=1$ we get
    \begin{align*}
        2\Per_2(z_i+z_j)_{i,j=1}^n &= [t_1\cdots t_n]2 G(1,1)^2\\
                                   &= \sum_{k=0}^n k!(n-k)! \sfe_k(z) \sfe_{n-k}(z)\big((n-2k)^2+n+2\big) \text{,}
    \end{align*}
    and the conclusion follows from dividing by $n!$.
\end{proof}    

\subsection{Ingredient 2. The polynomial as a limit}

The key idea in this part is to notice that the coefficient of $z_m$ in $P_{m,\beta}$ is still a polynomial in the same class, now in $m-1$ variables. We record this basic fact as a separate result.

\begin{lem}[Coefficient extraction]
    \label{lem:CoefficientPmbeta}
    For $m \geq 2$, and $\beta_m\in R$ we have
    \[ [z_m] P_{m,\beta} = \frac{m+3}{m} P_{m-1,\beta_{m-1}} \text{,} \]
    where $\beta_{m-1}:=\frac{(m+1)(\beta_m+1)}{m+3}$. Furthermore, $f(m,\beta_m):=\frac{\beta_m-m-2}{(m+2)(m+3)}$ is fixed, in the sense that $f(m,\beta_m)=f(m-1,\beta_{m-1})$.
\end{lem}
\begin{proof}
    We denote the $k$-th symmetric sum of the $z_1,\ldots,z_{m-1}$ by
    \[ E_k := \sfe_k(z_1,\ldots,z_{m-1}) \]
    for $1 \leq k \leq m-1$, with the convention that $E_0 := 1$ and $E_{-1} = E_m = 0$. Notice that
    \[ \sfe_k(z_1,\ldots,z_{m-1},z)=zE_{k-1}+E_k \text{,} \]
    so 
    \[ P_{m,\beta}(z_1,\dots,z_m) = \sum_{k=0}^m \frac{(m-2k)^2+\beta}{\binom{m}{k}}(z_m E_{k-1}+E_k)(z_m E_{m-1-k}+E_{m-k}) \text{.} \]
    Using the algebraic identity 
    \[ [(m-2-2k)^2+\beta](k+1)+[(m-2k)^2+\beta](m-k)=(m+3)(m-1-2k)^2+(\beta+1)(m+1) \text{,} \]
    we compute
    \begin{align*}
        [z_m] P_{m,\beta} &= \frac{1}{m!}\sum_{k=0}^{m}[(m-2k)^2+\beta] k!(m-k)! (E_{k-1}E_{m-k}+E_kE_{m-1-k})\\
                          &= \frac{1}{m!}\sum_{k=1}^{m}[(m-2k)^2+\beta] k!(m-k)! E_{k-1}E_{m-k} \\
                          &\qquad +\frac{1}{m!} \sum_{k=0}^{m-1}[(m-2k)^2+\beta] k!(m-k)! E_kE_{m-1-k}\\
                          &= \frac{1}{m!}\sum_{k=0}^{m-1}[(m-2-2k)^2+\beta](k+1) \Big[ k!(m-1-k)! E_{k}E_{m-1-k}\Big]\\ &\quad +\frac{1}{m!} \sum_{k=0}^{m-1}[(m-2k)^2+\beta](m-k) \Big[k!(m-1-k)! E_kE_{m-1-k}\Big] \\
                          &= \frac{1}{m!}\sum_{k=0}^{m-1} \Big[(m+3)(m-1-2k)^2 +(\beta+1)(m+1)\Big] \\
                          &\qquad \Big[ k!(m-1-k)! E_{k}E_{m-1-k}\Big]\\
                          &=\frac{m+3}{m}\frac{1}{(m-1)!} \sum_{k=0}^{m-1} \Big[(m-1-2k)^2 +\tfrac{(\beta+1)(m+1)}{m+3}\Big] \\
                          &\qquad \Big[ k!(m-1-k)! E_{k}E_{m-1-k}\Big] \\
                          &=\frac{m+3}{m} P_{m-1, \frac{(m+1)(\beta+1)}{m+3} } \text{,}
    \end{align*}
    as desired. The second claim follows from a simple computation:
    \begin{align*}
        f(m-1,\beta_{m-1}) &= \frac{\frac{(m+1)(\beta_m+1)}{m+3}-(m-1)-2}{(m+1)(m+2)}\\
                           &= \frac{(m+1)(\beta_m+1)-(m+1)(m+3)}{(m+1)(m+2)(m+3)}\\
                           &=f(m,\beta_m) \text{.}
    \end{align*}
\end{proof}

With this in hand we can prove the claimed limit.

\begin{proof}[Proof of \cref{prop:step2}]
    For $m \geq n+1$, iterating Lemma \ref{lem:CoefficientPmbeta}, we have
    \begin{align*}
        [z_{n+1} \cdots z_m] P_{m,-1}(z_1,\ldots,z_m) &= \frac{(m+3)(m+2)\cdots (n+4)}{m(m-1)\cdots(n+1)} P_{n,\beta_n}(z_1,\ldots,z_n) \\
                                                      &= \frac{(m+3)(m+2)(m+1)}{(n+3)(n+2)(n+1)} P_{n,\beta_n}(z_1,\ldots,z_n) \text{,}
    \end{align*}
    where 
    \[ \frac{\beta_n-n-2}{(n+2)(n+3)}=f(n,\beta_n)=f(n+1,\beta_{n+1})=\cdots=f(m,\beta_m)=f(m,-1)=\frac{-1}{m+2} \text{.} \]
    So 
    \[ \beta_n = n+2-\frac{(n+2)(n+3)}{m+2} \text{,} \]
    and letting $m\to\infty$ we get the desired pointwise limit. The fact that the limit holds uniformly on compact sets follows easily from the fact that the polynomials have fixed degree $n$. Indeed, let
    \[ F_m(z_1,\ldots,z_n) := \tfrac{(n+1)(n+2)(n+3)}{(m+1)(m+2)(m+3)} [z_{n+1} \cdots z_m] P_{m,-1}(z_1,\ldots,z_m) \]
    be the polynomials inside the limit, let $F := P_{n,n+2}$, and write
    \[ F_m(z_1,\ldots,z_n) = \sum_{|\alpha| \leq n} c_{m,\alpha}z^{\alpha} \text{ and } F(z_1\ldots,z_n) = \sum_{|\alpha| \leq n} c_{\alpha} z^{\alpha} \text{,} \]
    where the sums are over $n-$tuples $\alpha=(\alpha_1,\dots,\alpha_n)\in \mathbb{N}^n$ and $z^\alpha:=z_1^{\alpha_1}z_2^{\alpha_2}\cdots z_n^{\alpha_n}$. Then for any compact set $K \subseteq \bC^n$, we have
    \[ \sup_{z \in K} |F_m(z) - F(z)| \leq \sum_{|\alpha| \leq n} |c_{m,\alpha} - c_{\alpha}| \sup_{z \in K} |z|^{\alpha} \to 0 \]
    so $F_m \to F$ uniformly on $K$.
\end{proof}

\subsection{Ingredient 3. Real stability of \texorpdfstring{$P_{m,-1}$}{Pm-1}}

In this section we use induction over odd integers to show that $P_{m,-1}$ is real stable. The key idea is to use a polar derivative and polarization. First we require a technical result.

\begin{lem}
    \label{lem:technical}
    For an odd integer $m\geq 5$, fix complex numbers $E_{-1},E_0,E_1,\ldots,E_{m}$ with $E_{-1}=E_{m}=0$. Define the quadratic polynomials
    \[ p(z):=\sum_{k=0}^{m}[(m-2k)^2-1] k!(m-k)! (zE_{k-1}+E_k)(zE_{m-1-k}+E_{m-k}) \text{,} \]
    and
    \begin{align*}
        q(z) &:= \sum_{k=1}^{m-1} \bigl((m-2k)^2-1\bigr)(k-1)!(m-1-k)! \\
             &\qquad \big[z(m-k)E_{k-1}+kE_{k}\big]\big[zkE_{m-1-k}+(m-k)E_{m-k}\big] \text{.}
    \end{align*}
    Then $[z^2]p = [z^2]q$, $[z]p = \frac{m+3}{m-3}[z]q$, and $[z^0]p = [z^0]q$. Moreover, if $q(z)$ is stable, then $p(z)$ is stable.
\end{lem}
\begin{proof}
    Using $E_{-1}=E_{m}=0$, it can be readily checked that quadratic terms coincide:
    \[ [z^2]p = \sum_{k=1}^{m-1}[(m-2k)^2-1] k!(m-k)! E_{k-1}E_{m-1-k}=[z^2]q \text{.} \]
    Similarly, the constant terms coincide:
    \[ [z^0]p = \sum_{k=1}^{m-1}[(m-2k)^2-1] k!(m-k)! E_{k}E_{m-k}=[z^0]q \text{.} \]
    To simplify the linear term, notice first that
    \[ [(m-2-2k)^2-1](k+1)+[(m-2k)^2-1](m-k)=(m+3)(m-1-2k)^2 \text{.} \]
    Then, we compute
    \begin{align*}
        [z]p &= \sum_{k=0}^{m}[(m-2k)^2-1] k!(m-k)! (E_{k-1}E_{m-k}+E_kE_{m-1-k})\\
             &= \sum_{k=1}^{m}[(m-2k)^2-1] k!(m-k)! E_{k-1}E_{m-k} \\
             &\qquad + \sum_{k=0}^{m-1}[(m-2k)^2-1] k!(m-k)! E_kE_{m-1-k}\\
             &= \sum_{k=0}^{m-1}[(m-2-2k)^2-1](k+1) \Big[ k!(m-1-k)! E_{k}E_{m-1-k}\Big]\\ &\quad + \sum_{k=0}^{m-1}[(m-2k)^2-1](m-k) \Big[k!(m-1-k)! E_kE_{m-1-k}\Big] \\
             &= \sum_{k=0}^{m-1} (m+3)(m-1-2k)^2  \Big[ k!(m-1-k)! E_{k}E_{m-1-k}\Big] \text{.}
    \end{align*}
    Similarly, using
    \[ [(m-2-2k)^2-1](m-1-k) +[(m-2k)^2-1]k =(m-3)(m-1-2k)^2 \text{,} \]
    we obtain
    \begin{align*}
        [z]q &= \sum_{k=0}^{m}[(m-2k)^2-1] (k-1)!(m-k-1)! \\
             &\qquad [(m-k)^2E_{k-1}E_{m-k}+k^2E_kE_{m-1-k}) \\
             &= \sum_{k=0}^{m-1}[(m-2-2k)^2-1](m-1-k) \Big[ k!(m-1-k)! E_{k}E_{m-1-k}\Big] \\
             &\quad + \sum_{k=0}^{m-1}[(m-2k)^2-1]k \Big[k!(m-1-k)! E_kE_{m-1-k}\Big] \\
             &= \sum_{k=0}^{m-1} (m-3)(m-1-2k)^2  \Big[ k!(m-1-k)! E_{k}E_{m-1-k}\Big] \text{.}
    \end{align*}
    So $(m-3)[z]p=(m+3)[z]q$ as desired.

    For the stability result we notice that if $p(z)=az^2+2bz+c$ is stable, by \cite[Lemma 4.1]{Wagner2011}, its polarization $\hat{p}(z_1,z_2)=az_1z_2+b(z_1+z_2)+c$ is also stable. Then, since $r:=\frac{m+3}{m-3}>1$ there is a positive real number $t:=r+\sqrt{r^2-1}>0$ such that $2r=t+\frac{1}{t}$. Letting $z_1=ty$ and $z_2=t^{-1}y$ we conclude that
    \[ q(y):=\hat{p}(ty,t^{-1}y)=ay^2+2bry+c \]
    is stable, as desired.
\end{proof}

With this in hand, we can prove the claim concerning real stability of $P_{m,-1}$.

\begin{proof}[Proof of \cref{prop:step3}]
    We proceed by induction on odd $m \geq 3$. The base case $m=3$ is
    \[ P_{3,-1}(z_1,z_2,z_3)=16z_1z_2z_3 \text{,} \]
    which is trivially real stable. Suppose $m \geq 5$ is odd and suppose that $P_{m-2,-1}$ is real stable. We will show that $P_{m,-1}$ is stable by proving the equivalent claim that for arbitrary $z_1,\ldots,z_{m-1} \in \bH^+$ the polynomial
    \[ p(z) := m!\, P_{m,-1}(z_1,\ldots,z_{m-1},z) \]
    is stable. We denote the $k$-th symmetric sum of the $z_1,\ldots,z_{m-1}$ by
    \[ E_k := \sfe_k(z_1,\ldots,z_{m-1}) \]
    for $1 \leq k \leq m-1$, with the convention that $E_0:=1$ and $E_{-1}=E_m=0$. Notice that
    \[ \sfe_k(z_1,\ldots,z_{m-1},z)=zE_{k-1}+E_k \text{,} \]
    so
    \[ p(z)=m! \sum_{k=0}^{m}\frac{(m-2k)^2-1}{\binom m k}(zE_{k-1}+E_k)(zE_{m-1-k}+E_{m-k}) \text{.} \]
    By \cref{lem:technical}, to show that $p(z)$ is stable, it is enough to show that the polynomial
    \begin{align}
        q(z) &= \sum_{k=1}^{m-1} \bigl((m-2k)^2-1\bigr)(k-1)!(m-1-k)! \nonumber \\
             &\qquad \big[z(m-k)E_{k-1}+kE_{k}\big]\big[zkE_{m-1-k}+(m-k)E_{m-k}\big] \label{eq:q.pol}
    \end{align}
    is stable. In the rest of the proof we will fix $z \in \bH$ and show that $q(z) \neq 0$.

    For this, consider the polynomial $f(x):= \prod_{j=1}^{m-1}(x+z_k)$ and denote its $z$-polar derivative by $g(x):=(m-1) f(x)+(z-x)f'(x)$. Since $f(x)=\sum_{k=0}^{m-1} E_k x^{m-1-k}$, a simple computation yields
    \[ g(x)=\sum_{k=1}^{m-1} (z(m-k)E_{k-1}+kE_{k})x^{m-1-k} \text{.} \]
    Notice that the leading coefficient of $g$ is 
    \[ L:=(m-1)z+\sum_{i=1}^{m-1}z_i\in\bH \text{.} \]
    On the other hand, since the roots of $f(x)$ are $-z_1,\dots,-z_{m+1}\in -\bH^+$, and $z\notin -\bH^+$, a classical result of Laguerre (see for instance \cite[Theorem 3.1]{Mar49}) shows that all the roots of $g$ are in $-\bH^+$. Thus, we may rewrite $g$ as 
    \[ g(x)=L\prod_{j=1}^{m-2}(x+\lambda_j) \]
    with $\lambda_1,\ldots,\lambda_{m-2}\in\bH^+$, while Vieta's formulas yield the identity
    \[ (z(m-k)E_{k-1}+kE_{k}) = L \sfe_{k-1}(\lambda_1,\dots,\lambda_{m-2}) \text{.} \]
    Thus, we can rewrite \eqref{eq:q.pol} as 
    \begin{align*}
        q(z) &= \sum_{j=0}^{m-2} \bigl((m-2-2j)^2-1\bigr)j!(m-2-j)! \\
             &\qquad [L \sfe_j(\lambda_1,\dots,\lambda_{m-2})][L \sfe_{m-j}(\lambda_1,\dots,\lambda_{m-2})] \\
             &= L^2 (m-2)! P_{m-2,-1}(\lambda_1,\dots,\lambda_{m-2})
    \end{align*}
    By the induction hypothesis $P_{m-2,-1}$ is real stable, and since $\lambda_1,\ldots,\lambda_{m-2} \in \bH^+$ we conclude that $q(z)\neq 0$.
\end{proof}

\section{Real-rootedness of product, sum and difference}
\label{sec:RealRootedness}

In this section we prove the three claims in \cref{thm:realroots.intro}. Since each has a different approach we separate it in three distinct results.

\begin{thm}
    \label{thm:PositiveRoots}
    If $p \in \cP_n(\bR_{\geq 0})$, then $\cT_n(p) \in \cP_n(\bR_{\geq 0})$.
\end{thm}
\begin{proof}
    Let $\lambda_1,\ldots,\lambda_n \geq 0$ be the roots of $p$. Fix $x \in \bC \setminus \bR_{\geq 0}$ and pick $w \in \bH^+$ with $x = w^2$. Take
    \begin{align*}
        z_i &= \frac{w-\lambda_i}{w+\lambda_i} = \frac{(w-\lambda_i)(\overline{w}+\lambda_i)}{(w+\lambda_i)(\overline{w}+\lambda_i)} = \frac{|w|^2 + \lambda_i(w-\overline{w}) - \lambda_i^2}{|w+\lambda_i|^2} \\
            &= \frac{|w|^2 - \lambda_i^2 + 2\lambda_i i \Im(w)}{|w+\lambda_i|^2}
    \end{align*}
    so that
    \[ \Im(z_i) = \frac{2\lambda_i \Im(w)}{|w+\lambda_i|^2} > 0 \text{.} \]
    By \cref{thm:PermanentStable.intro}, we have $\Per_2(z_i+z_j)_{i,j=1}^n \neq 0$.
    
    Now let us connect this back to $\cT_n(p)$. We have
    \begin{align*}
        z_i + z_j &= \frac{(w+\lambda_j)(w-\lambda_i) + (w+\lambda_i)(w-\lambda_j)}{(w+\lambda_i)(w+\lambda_j)} \\
                  &= \frac{w^2+\lambda_j w - \lambda_i w - \lambda_i \lambda_j + w^2 - \lambda_j w + \lambda_i w - \lambda_i \lambda_j}{(w+\lambda_i)(w+\lambda_j)} \\
                  &= \frac{2(w^2 - \lambda_i \lambda_j)}{(w+\lambda_i)(w+\lambda_j)}
    \end{align*}
    so
    \begin{align*}
        \Per_2(z_i+z_j)_{i,j=1}^n &= \sum_{\sigma \in S_n} 2^{\#(\sigma)} \prod_{i=1}^n (z_i+z_{\sigma(i)}) \\
                                  &= \sum_{\sigma \in S_n} 2^{\#(\sigma)} \prod_{i=1}^n \frac{2(w^2-\lambda_i \lambda_{\sigma(i)})}{(w+\lambda_i)(w+\lambda_{\sigma(i)})} \\
                                  &= \frac{2^n}{\prod_{i=1}^n (w+\lambda_i)^2} \sum_{\sigma \in S_n} 2^{\#(\sigma)} \prod_{i=1}^n (w^2 - \lambda_i \lambda_{\sigma(i)}) \\
                                  &= \frac{2^n}{\prod_{i=1}^n (w+\lambda_i)^2} \Per_2(w^2 - \lambda_i \lambda_j)_{i,j=1}^n
    \end{align*}
    and $\Per_2(w^2-\lambda_i \lambda_j)_{i,j=1}^n \neq 0$.
\end{proof}

\begin{thm}
    \label{thm:sum.real.roots}
    If $p \in \cP_n(\bR)$, then $\cS_n(p) \in \cP_n(\bR)$.
\end{thm}
\begin{proof}
    Let $a_1,\ldots,a_n\in\bR$ be the roots of $p$, let $A:=\diag(a_1,\ldots,a_n)$, and let $B=UAU^*$. For $t>\max\{0,-\min_j a_j\}$, let
    \[ p_t(x)=p(x-t)=c_x(A+tI_n) \text{,} \]
    so all roots of $p_t$ are strictly positive. The matrix identity
    \[ (B+tI_n)(B+tI_n)^T =t^2I_n+t(B+B^T)+BB^T \]
    implies that
    \begin{align*}
        t^{-n}\cT_n(p_t)(t^2+tx) &= \bE[ t^{-n}\det( t^2I_n+tx I_n-(B+tI_n)(B+tI_n)^T) ] \\
                                 &= \bE[\det\bigl(xI_n-(B+B^T)-t^{-1}BB^T\bigr)] \text{.}
    \end{align*}
    By \cref{thm:PositiveRoots}, the left-hand side is a monic real-rooted polynomial in $x$. As $t\to\infty$, the right-hand side converges coefficientwise to $\cS_n(p)(x)$. Indeed, its coefficients are polynomials in $t^{-1}$ whose constant terms are the corresponding coefficients of $\cS_n(p)$, and this is preserved by taking expectations. The set of monic real-rooted polynomials of fixed degree is closed under coefficientwise limits, so we conclude that $\cS_n(p)$ is real-rooted.
\end{proof}

\begin{thm}
    \label{thm:difference.real.roots}
    If $p \in \cP_n(\bR)$, then $\cD_n(p) \in \cP_n(\bR)$.
\end{thm}
\begin{proof}
    Denote by $\Sym(p)$ as the symmetrization of $p$, namely $p(x)\boxplus_n p(-x)$. It is a simple fact \cite[Lemma 3.8]{CMP}, that $\Sym(p)$ is an even polynomial, so its odd coefficients vanish. On the other hand, using \cref{eq:conv.coef.intro}, the even coefficients are given by
    \begin{align*}
        \sfe_{2k}(\Sym(p)) &= \sum_{j=0}^{2k} \frac{(n)_{2k}}{(n)_j (n)_{2k-j}} \sfe_j(p)\sfe_{2k-j}(p(-x)) \\
                           &= 2\sum_{j=0}^{k} \frac{(n)_{2k}}{(n)_{j} (n)_{2k-j}} (-1)^j \sfe_j(p) \sfe_{2k-j}(p) \text{.}
    \end{align*}
    Using \cref{thmp:TransposeSum} with $y_1=1$ and $y_1=-1$ we also have $\sfe_k(\cD_n(p)) = 0$ for odd $k$, while for even coefficients we get
    \begin{align*}
        \sfe_{2k}(\cD_n(p)) &= \sum_{j=0}^{k} \frac{(n)_{2k}(-1)^{j} }{(n+1)_j (n)_{2k-j}} (\sfe_j(p) \sfe_{2k-j}(p) - \sfe_{j-1}(p) \sfe_{2k-j+1}(p)) \\
                            &= \sum_{j=0}^{k} \left( \frac{(n)_{2k}(-1)^{j} }{(n+1)_j (n)_{2k-j}}-\frac{(n)_{2k}(-1)^{j+1} }{(n+1)_{j+1} (n)_{2k-j-1}} \right) \sfe_j(p) \sfe_{2k-j}(p) \\
                            &= \sum_{j=0}^{k} \left( n+1-j+n-2k+j+1 \right) \frac{(n)_{2k}(-1)^{j} }{(n+1)_{j+1} (n)_{2k-j}} \sfe_j(p) \sfe_{2k-j}(p) \\
                            &=  2 \frac{n+1-k}{n+1}\sum_{j=0}^{k} \frac{(n)_{2k}(-1)^{j} }{(n)_{j} (n)_{2k-j}} \sfe_j(p) \sfe_{2k-j}(p) \\
                            &=  \frac{n+1-k}{n+1} \sfe_{2k}(\Sym(p)) \text{.}
    \end{align*}
    This means that we have the identity 
    \[ (x^{n+2}\Sym(p))'=2(n+1)x^{n+1} \cD_n(p) \text{.} \]
    Indeed, a direct computation yields
    \begin{align*}
        2(n+1)x^{n+1} \cD_n(p) &= \sum_{k=0}^{\lfloor n/2\rfloor} (-1)^k x^{2n+1-2k} 2(n+1) \sfe_{2k}( \cD_n(p)) \\
                               &= \sum_{k=0}^{\lfloor n/2\rfloor} (-1)^k x^{2n+1-2k} (2n+2-2k) \sfe_{2k}(\Sym(p)) \text{,}
    \end{align*}
    which is the derivative of $x^{n+2}\Sym(p)$.

    Finally, since $p$ is real-rooted, we know that $\Sym(p)$ is real-rooted, and so is $x^{n+2}\Sym(p)$. Differentiating, we see that $2(n+1) x^{n+1} \cD_n(p)$ is real-rooted, and we conclude that $\cD_n(p)$ is real-rooted.
\end{proof}

\section{Convergence to free convolution}
\label{sec:Convergence}

In this section, we will show that the asymptotics of $\cS_n$ and $\cT_n$ are described by free convolution, as claimed in the introduction. In fact, we will be able to work with any self-adjoint polynomial in $UAU^*$ and $(UAU^*)^T$.

The fundamental problem addressed in this section is that for a random self-adjoint matrix $H$, there are two natural probability measures to compare. One can average the empirical spectral distribution $\rho(H)$, or one can first average the characteristic polynomial and then take its empirical root distribution $\rho(\bE c_z(H))$. The first measure is supported on $\bR$. As we shall see, the second can have nonreal points in its support in every dimension $n\geq 2$. Our aim is to show that, for the model considered here, the two measures nevertheless have the same weak limit.

For $n \geq 1$, let $A_n = \diag(a_1^{(n)},\ldots,a_n^{(n)})$ with $a_1^{(n)},\ldots,a_n^{(n)} \in \bR$, let $U$ be a Haar random matrix from $\cU_n$, and write
\[ X_n=X_n(U)=UA_nU^* \text{ and } p_n(z)=c_z(A_n) \text{.} \]
We give $\bC \la x,y \ra$ the involution determined by $x^*=x$ and $y^*=y$, extended by conjugating coefficients and reversing words. For $P \in \bC \la x,y \ra$, let
\begin{align*}
    H_n(U)&=P(X_n,X_n^T),&
    \chi_{P,n}(z)&=\bE c_z(H_n(U)),\\
    \sigma_{P,n}&=\bE\rho(H_n(U)),&
    \eta_{P,n}&=\rho(\chi_{P,n}).
\end{align*}
The notation agrees with the operations introduced earlier. Indeed, by \cref{thm:TransposeSum} and \cref{thm:TransposeMult}, we have
\[ \chi_{\alpha x+\beta y,n}=\cS_n^{\alpha,\beta}(p_n) \text{ and } \chi_{xy,n}=\cT_n(p_n) \text{,} \]
where the first operation uses the displayed coefficients $\alpha,\beta$.

\begin{thm}\label{thm:Convergence}
    Suppose that there is some $M > 0$ such that $\|A_n\|_{op}\leq M$ for all $n \geq 1$, and that there is a measure $\mu \in \cM(\bR)$ such that $\rho(p_n) \to \mu$ weakly. Let $a,b$ be free self-adjoint elements with common distribution $\mu$ in a tracial $C^*$-probability space with faithful trace $\tau$.

    For every self-adjoint $P\in\bC\la x,y\ra$, both $\sigma_{P,n}$ and $\eta_{P,n}$ converge weakly on $\bC$ to the distribution $\mu_P$ of $P(a,b)$. In particular, if $\zeta_{1,n},\ldots,\zeta_{n,n}$ are the zeros of $\chi_{P,n}$, then for every bounded continuous $f:\bC\to\bC$,
    \[ \lim_{n\to\infty}\frac1n\sum_{j=1}^n f(\zeta_{j,n}) =\int_{\bR} f(t)\,d\mu_P(t) \text{.} \]
\end{thm}

\begin{cor}
    \label{cor:free-convolutions}
    For $\alpha,\beta \in \bR$, we have $\rho(\cS_n^{\alpha,\beta}(p_n)) \to D_{\alpha} \mu \boxplus D_{\beta} \mu$ weakly. If $A_n \geq 0$ for all $n \geq 1$, then $\rho(\cT_n(p_n)) \to \mu \boxtimes \mu$ weakly. If $A_n\leq0$ for all $n \geq 1$, then $\rho(\cT_n(p_n)) \to D_{-1} \mu \boxtimes D_{-1} \mu$ weakly.
\end{cor}
\begin{proof}
    The claim concerning $\cS_n^{\alpha,\beta}$ follows immediately from \cref{thm:Convergence} by taking $P(x,y) = \alpha x + \beta y$ and using the definition of free additive convolution \cite[Definition 12.1]{NS-book}.

    For the product, we need to use the usual trick (see e.g. \cite[Definition 14.1]{NS-book}) to deal with the failure of $xy$ to be self-adjoint, even when $x$ and $y$ are self-adjoint. For $A_n\geq0$, let $B_n=A_n^{1/2}$ and $Y_n=UB_nU^*$. Then $Y_n^2=X_n$ and $(Y_n^T)^2=X_n^T$. The identity $c_z(RS)=c_z(SR)$ for square matrices gives
    \[ c_z(X_nX_n^T)=c_z\bigl(Y_n^2(Y_n^T)^2\bigr)=c_z\bigl(Y_n(Y_n^T)^2Y_n\bigr) \text{.} \]
    This identity holds also when $A_n$ is singular. The matrices $B_n$ are uniformly bounded and $\rho(B_n)$ converges weakly to the image of $\mu$ under $t\mapsto\sqrt t$. Apply \cref{thm:Convergence} to $B_n$ and the self-adjoint polynomial $xy^2x$. Since $a^{1/2}$ and $b^{1/2}$ are free with the latter law, the limit is the distribution of $a^{1/2}ba^{1/2}$, namely $\mu\boxtimes\mu$ \cite[Definition~14.1]{NS-book}. The identification with $\rho(\cT_n(p_n))$ follows from \cref{thm:TransposeMult}. Finally, replacing $A_n$ by $-A_n$ leaves $X_nX_n^T$ unchanged, proving the nonpositive case.
\end{proof}

\subsection{A self-adjoint polynomial with nonreal zeros}
\label{ssec:nonreal}

Before proving \cref{thm:Convergence}, let us explain why it is necessary to consider measures on $\bC$.

\begin{prop}\label{prop:nonreal}
    Let $P(x,y)=(x-y)^2$. For every $n\geq2$ and every nonscalar
    real diagonal $A_n$, the polynomial $\chi_{P,n}$ has a nonreal
    conjugate pair of zeros. Its only possible real zero is $0$.
\end{prop}

\begin{proof}
Fix $n$ and write $a_i=a_{i,n}$, $A=A_n$ and $K(U)=X_n(U)-X_n(U)^T$.
Since $K(U)^*=K(U)$ and $K(U)^T=-K(U)$, its eigenvalues are real
and symmetric about zero.  Put $d=\lfloor n/2\rfloor$ and
$r=n-2d$. The eigenvalues can be listed as $d$ pairs
$\pm s_j(U)$, $s_j(U)\geq0$, together with $r$ additional zeros.
Consequently
\begin{equation}\label{eq:squared-difference}
    c_z(K(U)^2)=z^r\prod_{j=1}^d\bigl(z-s_j(U)^2\bigr)^2.
\end{equation}
For every real $t\neq0$, the continuous function
$U\mapsto t^{-r}c_t(K(U)^2)$ is nonnegative and takes the
strictly positive value $t^{2d}$ at $I_n$. Haar probability
assigns positive mass to every nonempty open set. It follows
that $t^{-r}\chi_{P,n}(t)>0$.

It remains to rule out $\chi_{P,n}(z)=z^n$. We have
\[
   \chi_{P,n}(z)=z^n-z^{n-1}\bE\Tr(K(U)^2)+R(z),
   \qquad \deg R\leq n-2.
\]
The trace in this formula is nonnegative. After permuting the entries
of $A$, which leaves the law of $X_n$ unchanged, assume $a_1\ne a_2$.
For $U_0=V\oplus I_{n-2}$, where
$\displaystyle V=2^{-1/2}\begin{pmatrix}1&i\\ i&1\end{pmatrix}$,
we have
\[
 V\begin{pmatrix}a_1&0\\ 0&a_2\end{pmatrix}V^*
 =\frac12\begin{pmatrix}
 a_1+a_2&i(a_2-a_1)\\ i(a_1-a_2)&a_1+a_2
 \end{pmatrix}.
\]
Thus $K(U_0)^2=(a_1-a_2)^2I_2\oplus0_{n-2}$. By continuity,
$\bE\Tr(K(U)^2)>0$. Since $\chi_{P,n}$ is monic with real
coefficients by \eqref{eq:squared-difference}, its nonzero roots
occur in nonreal conjugate pairs.
\end{proof}

\begin{rem}\label{rem:rank-one-zeros}
For $A_n=\diag(1,0,\ldots,0)$ we can find the pair explicitly.
Let $u$ be the first column of $U$ and put
$\displaystyle T=|u^Tu|^2=\big|\sum_{j=1}^n u_j^2\big|^2$.
The projections $X_n=uu^*$ and $X_n^T=\bar u u^T$ satisfy
$\Tr(X_nX_n^T)=T$. Their difference has rank at most two and
$\Tr(K(U)^2)=2(1-T)$. Hence
\[
     \chi_{P,n}(z)=z^{n-2}\bE(z-1+T)^2.
\]
For nonnegative integers $m_j$ with sum $k$, the one-column case
of \cref{thm:Weingarten} gives
\[
 \bE\prod_{j=1}^n|u_j|^{2m_j}
       =\frac{\prod_{j=1}^n m_j!}{n(n+1)\cdots(n+k-1)}.
\]
Indeed, there are $\prod_jm_j!$ admissible row permutations,
and the sum over all column permutations is the reciprocal of
the denominator. See \cite[Corollary~2.4]{CS06} and
\cite[Theorem~41 and Proposition~45]{K21}.
Invariance under diagonal phases cancels terms with unequal powers of
$u_j$ and $\bar u_j$ for any $j$. It follows that
\begin{align*}
 \bE T&=n\bE|u_1|^4=\frac{2}{n+1},\\
 \bE T^2&=n\bE|u_1|^8+
     4\binom n2\bE\bigl(|u_1|^4|u_2|^4\bigr)
     =\frac{8}{(n+1)(n+3)}.
\end{align*}
Consequently
\[
 \chi_{P,n}(z)=z^{n-2}
 \left(z^2-\frac{2(n-1)}{n+1}z+\frac{n-1}{n+3}\right),
 \qquad
 z_\pm=\frac{n-1}{n+1}\pm\frac{2i}{n+1}\sqrt{\frac{n-1}{n+3}},
\]
where $z_\pm$ are the two nonzero roots.
\end{rem}

\subsection{A comparison estimate for Haar unitaries}
\label{ssec:comparison}

To prove \cref{thm:Convergence}, we will first prove a critical estimate using a logarithmic Sobolev inequality for $\cU_n$. The point is to compare the two averaging procedures at a real point to the right of a common spectral interval. The concentration estimate used in this comparison will also apply at complex points.

\begin{lem}\label{lem:comparison}
Let $J=[\alpha,\beta]$ be a compact interval and let
$H:\cU_n\to\bC^{n\times n}$ take self-adjoint values with spectra
in $J$. Assume that, for all $U,V\in\cU_n$,
\[
       \|H(U)-H(V)\|_{HS}\leq L\|U-V\|_{HS}.
\]
Set $\sigma=\bE\rho(H(U))$ and $\chi(z)=\bE c_z(H(U))$.
For every real $t>\beta$ we have $\chi(t)>0$ and
\begin{equation}\label{eq:log-comparison}
 0\leq \frac1n\log\chi(t)-\int_J\log(t-s)\,d\sigma(s)
       \leq\frac{3L^2}{n(t-\beta)^2}.
\end{equation}
\end{lem}

\begin{proof}
We use the logarithmic Sobolev inequality of Meckes and Meckes
\cite[Appendix, Theorem~15]{MM13}. For real locally Lipschitz
$g$ on $\cU_n$ it gives
\[
 \operatorname{Ent}(g^2)\leq
 \frac{12}{n}\bE|\nabla g|(U)^2,
\]
where $ \displaystyle  |\nabla g|(U)=\limsup_{\substack{V\to U\\ V\ne U}}
               \frac{|g(V)-g(U)|}{\|V-U\|_{HS}}$ and 
entropy is taken with respect to Haar measure, i.e. for $Y\geq0$
we have $\operatorname{Ent}(Y)=\bE(Y\log Y)-(\bE Y)\log(\bE Y)$,
with the convention $0\log0=0$.

For completeness we give the Herbst argument
\cite[Section~5.1]{Ledoux-book}, \cite[proof of Theorem~5.5]{Meckes-book}.
For a real $B$-Lipschitz function $F$ on $\cU_n$ let
$h(u)=\log\bE e^{uF}$. Compactness makes $F$ bounded, so we
can differentiate under the expectation. Applying the inequality to
$g=e^{uF/2}$ and using $|\nabla g|\leq |u|Bg/2$ gives
\[
 (\bE e^{uF})\bigl(uh'(u)-h(u)\bigr)
   =\operatorname{Ent}(e^{uF})
   \leq\frac{3u^2 B^2}{n}\bE e^{uF}.
\]
For $u>0$ this yields $(h(u)/u)'\leq 3B^2/n$. Since $h(0)=0$,
$\lim_{v\downarrow0}h(v)/v=h'(0)=\bE F$. Integrating from $0$ to
$u$ and multiplying by $u$ gives the estimate for $u>0$ below.
Applying it to $-F$ gives the other sign, so
\begin{equation}\label{eq:haar-exponential}
 \log\bE e^{u(F-\bE F)}\leq\frac{3u^2B^2}{n}
 \qquad(u\in\bR).
\end{equation}

Now let $\lambda_1(U)\leq\cdots\leq\lambda_n(U)$ be the eigenvalues
of $H(U)$. For $t>\beta$, $c_t(H(U))\geq(t-\beta)^n>0$. Define
\[
 \ell(t;U)=\log c_t(H(U))=\sum_{j=1}^n\log(t-\lambda_j(U)).
\]
Then $\chi(t)=\bE e^{\ell(t;U)}$ and
$\displaystyle\bE\ell(t;U)=n\int_J\log(t-s)\,d\sigma(s)$.
The mean value theorem, Cauchy--Schwarz and the Hoffman--Wielandt
inequality for ordered Hermitian eigenvalues \cite{HW53} give
\begin{align*}
 |\ell(t;U)-\ell(t;V)|
 &\leq \frac{1}{t-\beta}\sum_{j=1}^n|\lambda_j(U)-\lambda_j(V)|\\
 &\leq \frac{\sqrt n}{t-\beta}\|H(U)-H(V)\|_{HS}
 \leq \frac{L\sqrt n}{t-\beta}\|U-V\|_{HS}.
\end{align*}
The middle expression in \eqref{eq:log-comparison} equals
$\displaystyle n^{-1}\log\bE e^{\ell(t;U)-\bE\ell(t;U)}$.
Jensen's inequality gives the lower bound. For the upper bound use
\eqref{eq:haar-exponential} with $F=\ell(t;\cdot)$,
$B=L\sqrt n/(t-\beta)$ and $u=1$.
\end{proof}

\subsection{Proof of the convergence theorem}
\label{ssec:zeros-proof}

\begin{proof}[Proof of \cref{thm:Convergence}]
We first find the limit of $\sigma_{P,n}$ using asymptotic freeness.
We then use \cref{lem:comparison} and a normal family argument to
locate the possible weak limits of $\eta_{P,n}$ and identify them.

\medskip\noindent\textbf{Step 1. Uniform estimates.}
Write $P=\sum_w c_w w$ as a finite sum over words in $x,y$, including
the empty word. Let $|w|$ denote word length and put
\[
 C=\sum_w|c_w|M^{|w|},\qquad J=[-C,C],\qquad
 L=1+2\sum_w|c_w||w|M^{|w|}.
\]
We have $\|H_n(U)\|_{op}\leq C$. The law $\mu$ is supported on
$[-M,M]$, so faithfulness gives $\|a\|,\|b\|\leq M$. Hence
$\mu_P$ is supported on $J$ as well. For $U,V\in\cU_n$,
\begin{align*}
 \|X_n(U)-X_n(V)\|_{HS}
 &\leq\|(U-V)A_nU^*\|_{HS}+\|VA_n(U^*-V^*)\|_{HS}\\
 &\leq2M\|U-V\|_{HS}.
\end{align*}
Transposition preserves both norms. Telescoping the difference of
two evaluations of a word of length $k\geq1$ gives $k$ terms.
In each term the changed factor has Hilbert--Schmidt norm at most
$2M\|U-V\|_{HS}$ and the other factors have operator norm at most $M$.
Summing over the words gives
\begin{equation}\label{eq:poly-HS}
             \|H_n(U)-H_n(V)\|_{HS}\leq L\|U-V\|_{HS}.
\end{equation}

\medskip\noindent\textbf{Step 2. The averaged eigenvalue measure.}
The ensemble $X_n$ is unitarily invariant and has limit distribution
$\mu$. Indeed, for every one-variable polynomial $q$,
\[
 \bE\operatorname{tr}_n q(X_n)=\operatorname{tr}_n q(A_n)
      =\int q(s)\,d\rho(p_n)(s)\longrightarrow\int q(s)\,d\mu(s),
\]
by the common support bound. Also $\Tr q(X_n)=\Tr q(A_n)$ is
deterministic. Thus all classical joint cumulants of order at least two
of such unnormalized traces vanish. In particular, the bounded
cumulants hypothesis of Mingo and Popa \cite[Corollary~29]{MP16}
holds. Their result gives asymptotic freeness of $X_n$ and $X_n^T$.
Since transposition preserves the marginal law, for every $k\geq0$,
\[
 \int_J s^k\,d\sigma_{P,n}(s)
   =\bE\operatorname{tr}_n(H_n(U)^k)
   \longrightarrow \tau(P(a,b)^k)
   =\int_J s^k\,d\mu_P(s).
\]
Polynomial approximation on $J$ proves that $\sigma_{P,n}$ converges
weakly to $\mu_P$.

\medskip\noindent\textbf{Step 3. The logarithmic potential.}
For $t>C$, \cref{lem:comparison} gives $\chi_{P,n}(t)>0$ and
\[
 0\leq\frac1n\log\chi_{P,n}(t)-\int_J\log(t-s)\,d\sigma_{P,n}(s)
 \leq \frac{3L^2}{n(t-C)^2}.
\]
The function $s\mapsto\log(t-s)$ is continuous on $J$. By Step~2,
\begin{equation}\label{eq:zero-potential}
 \lim_{n\to\infty}\frac1n\log\chi_{P,n}(t)
       =\int_J\log(t-s)\,d\mu_P(s),\qquad t>C.
\end{equation}

\medskip\noindent\textbf{Step 4. A common disk for the zeros.}
For $z\in\bC\setminus J$ set $d_z=\operatorname{dist}(z,J)$ and
\[
 \ell_n(z;U)=\log|c_z(H_n(U))|
      =\sum_{j=1}^n\log|z-\lambda_j(H_n(U))|.
\]
The derivative of $s\mapsto\log|z-s|$ on $J$ has absolute value at
most $1/d_z$. The argument in \cref{lem:comparison}, together with
\eqref{eq:poly-HS}, bounds the Lipschitz constant of $\ell_n(z;\cdot)$
by $L\sqrt n/d_z$. With $\ell_n(z)=\ell_n(z;U)$ we obtain from
\eqref{eq:haar-exponential}
\[
 \bE e^{\ell_n(z)-\bE\ell_n(z)}
                       \leq \exp(3L^2/d_z^2).
\]
On $\Omega=\widehat{\bC}\setminus J$, the complement of $J$ in
the Riemann sphere, define
\begin{equation}\label{eq:normalized-chi}
 \Phi_n(z)=\frac{\chi_{P,n}(z)}{z^n}
  \exp\left(-n\int_J\operatorname{Log}(1-s/z)\,d\sigma_{P,n}(s)\right),
 \qquad \Phi_n(\infty)=1.
\end{equation}
The principal logarithm is well defined since
$1-s/z\in(-\infty,0]$ would put $z$ on the segment from $0$ to $s$,
which is contained in $J$. The integrand is holomorphic in $z$,
locally uniformly for $s\in J$. Monicity and the power series in $1/z$ show
that $\Phi_n$ is holomorphic at infinity. Its finite zeros in
$\Omega$ are those of $\chi_{P,n}$ there, with the same multiplicities.
Since $\displaystyle\bE\ell_n(z)=n\int_J\log|z-s|\,d\sigma_{P,n}(s)$,
taking absolute values gives
\[
 |\Phi_n(z)|=|\chi_{P,n}(z)|e^{-\bE\ell_n(z)}
       \leq\bE e^{\ell_n(z)-\bE\ell_n(z)}
       \leq\exp(3L^2/d_z^2).
\]
This bound is locally uniform on $\Omega$, including at infinity
because $d_z\geq |z|-C$. Montel's theorem
\cite[Chapter~8, Section~3.2]{SS-book} gives a further subsequence
of every subsequence converging locally uniformly to a holomorphic
$\Phi$ with $\Phi(\infty)=1$. If some zeros $z_j$ of
$\chi_{P,n_j}$ tended to infinity, uniform convergence in the
coordinate $1/z$ along a further subsequence would give
$0=\lim_j\Phi_{n_j}(z_j)=\Phi(\infty)$. Thus all the zeros lie
in a common disk $|z|\leq T$ for some $T>C$.

\medskip\noindent\textbf{Step 5. Zeros away from the real interval $J $.}
For every $\varepsilon>0$ the number of zeros, with multiplicities, in
\[
 K_\varepsilon=\{z\in\bC:|z|\leq T,\ \operatorname{dist}(z,J)\geq\varepsilon\}
\]
is bounded independently of $n$. Otherwise take a subsequence on
which this number tends to infinity and then a further subsequence
as in Step~4. Since $\Omega$ is connected and $\Phi(\infty)=1$,
the zeros of $\Phi$ are isolated. Cover $K_\varepsilon$ by finitely
many open disks with closures disjoint from $J$ and boundaries
free of zeros of $\Phi$. On each boundary we eventually have
$|\Phi_{n_j}-\Phi|<|\Phi|$. By Rouch\'e's theorem
\cite[Chapter~3, Theorem~4.3]{SS-book}, each disk then contains as
many zeros of $\Phi_{n_j}$ as of $\Phi$, a contradiction. We have shown
\begin{equation}\label{eq:zeros-away}
 \eta_{P,n}\{z:\operatorname{dist}(z,J)\geq\varepsilon\}
      \leq C_\varepsilon/n .
\end{equation}

\medskip\noindent\textbf{Step 6. Identification of the limit.}
The measures $\eta_{P,n}$ are tight since the disk in Step~4
contains their supports. Hence every subsequence has a further
subsequence converging weakly to a probability measure $\eta$
\cite[Theorem~5.1]{Billingsley-book}. Applying the open-set inequality
\cite[Theorem~2.1]{Billingsley-book} to
$\{z:\operatorname{dist}(z,J)>\varepsilon\}$ and using
\eqref{eq:zeros-away} shows that $\eta$ is supported on $J$.

For real $t>T$, positivity and factorization of $\chi_{P,n}$ give
\[
 \frac1n\log\chi_{P,n}(t)
   =\frac1n\sum_{j=1}^n\log|t-\zeta_{j,n}|
   =\int_{|z|\leq T}\log|t-z|\,d\eta_{P,n}(z).
\]
The integrand is continuous on the common compact disk. Passing to the
chosen subsequence and applying \eqref{eq:zero-potential} gives
\[
 \int_J\log(t-s)\,d\eta(s)=\int_J\log(t-s)\,d\mu_P(s),\qquad t>T.
\]
The series $\displaystyle\log(t-s)=\log t-\sum_{k\geq1}s^k/(kt^k)$
converges uniformly in $s\in J$. Comparing coefficients in $1/t$
gives equality of all moments of $\eta$ and $\mu_P$. The fact that $\eta$
is supported on $J$ is essential here, since holomorphic moments
alone need not determine a measure on a complex disk. On the real
interval $J$, polynomial approximation gives $\eta=\mu_P$.
This identifies every subsequential limit and completes the proof.
\end{proof}

\subsection{A product with a limit on the unit circle}
\label{ssec:circle-product}

Let us finish this section with another example of how our results apply to non-real polynomials and measures. If we apply $\cT_n$ to a polynomial with both positive and negative roots, such as $(x-1)^m (x+1)^m$, we are no longer in the world of real-rooted polynomials, but we can still apply our convergence results using $\cS_n$ and prove an interesting result.

\begin{prop}\label{prop:circle}
    In dimension $n=2m$ take $A_{2m}=\diag(I_m,-I_m)$. Then
    $\rho(\cT_{2m}(p_{2m}))$ converges weakly on $\bC$ to uniform
    probability on $\mathbb T=\{z\in\bC:|z|=1\}$.
\end{prop}
\begin{proof}
Write $B=X_{2m}$ and $C=X_{2m}^T$. Both are self-adjoint
involutions. The projections $E=(I_{2m}+B)/2$ and $F=(I_{2m}+C)/2$
have rank $m$. We describe the two-subspace decomposition, including
coincident and orthogonal directions. For the case of generic position
see Halmos \cite[Theorem~2]{H69}.

Let $V,W:\bC^m\to\bC^{2m}$ be isometries onto the ranges of $E,F$.
A singular value decomposition of $V^*W$ gives orthonormal bases
$(v_j)$ and $(w_j)$ of these ranges with
$\la v_j,w_k\ra=\delta_{jk}c_j$, $0\leq c_j\leq1$. Put
$s_j=(1-c_j^2)^{1/2}$. For $c_j<1$ the vectors
$v'_j=(w_j-c_jv_j)/s_j$ are orthonormal in $(\operatorname{ran}E)^\perp$.
Complete them to an orthonormal basis of that space using the indices
with $c_j=1$. For those indices $w_j=v_j$, so that
$w_j=c_jv_j+s_jv'_j$ for every $j$. The planes spanned by $v_j,v'_j$
therefore reduce both involutions. On the $j$th plane they have matrices
\[
 B_j=\begin{pmatrix}1&0\\0&-1\end{pmatrix},\qquad
 C_j=\begin{pmatrix}2c_j^2-1&2c_js_j\\2c_js_j&1-2c_j^2\end{pmatrix}.
\]
We obtain $c_z(B_j+C_j)=z^2-4c_j^2$ and
$c_z(B_jC_j)=(z+1)^2-4c_j^2z$. Define
$\displaystyle q_m(r)=\bE\prod_{j=1}^m(r-4c_j^2)$.
Multiplying the block determinants before taking expectations gives
\begin{align}
 \cS_{2m}(p_{2m})(z)&=q_m(z^2),\label{eq:sum-block}\\
 \cT_{2m}(p_{2m})(z)&=z^m q_m(2+z+z^{-1}).\label{eq:product-block}
\end{align}
The expression in \eqref{eq:product-block} extends polynomially
through $z=0$ with constant term one.

By \eqref{eq:sum-block}, $\rho(q_m)$ is the image of
$\rho(\cS_{2m}(p_{2m}))$ under $z\mapsto z^2$, also for zeros at
the origin. Thus \cref{thm:Convergence} for $P=x+y$ gives weak
convergence of $\rho(q_m)$ to the law of $(a+b)^2$, where $a,b$ are
free with common law $(\delta_{-1}+\delta_1)/2$.
Faithfulness gives $a^2=b^2=1$. Hence $u=ab$ is unitary and
$\tau(u^k)=0$ for $k\geq1$ since $(ab)^k$ is an alternating
product of centered free elements. The negative moments vanish
by conjugation. By density of Laurent polynomials in $C(\mathbb T)$
\cite[Theorem~7.33]{Rudin-book}, the spectral law of $u$ is uniform
on $\mathbb T$. It follows from $(a+b)^2=2+u+u^*$ that its law
is that of $2+2\cos\Theta$ with $\Theta$ uniform on $[0,2\pi]$.

Each zero $r$ of $q_m$ contributes the two roots $z_1(r),z_2(r)$
of $z^2-(r-2)z+1$ to \eqref{eq:product-block}, with multiplicities.
For a bounded continuous $h:\bC\to\bC$ set
\[
      H(r)=\tfrac12\bigl(h(z_1(r))+h(z_2(r))\bigr).
\]
This function is bounded and continuous on $\bC$. Away from $0,4$
the quadratic formula gives two continuous local branches and their
order does not affect $H$. At $0$ and $4$ the two roots coalesce.
For $r=2+2\cos\theta$ they are $e^{i\theta}$ and $e^{-i\theta}$.
Consequently
\[
 \int_{\bC} h\,d\eta_{xy,2m}
   =\int_{\bC} H\,d\rho(q_m)
   \longrightarrow \frac1{2\pi}\int_0^{2\pi}h(e^{i\theta})\,d\theta .
 \qedhere
\]
\end{proof}

\section*{Acknowledgements}

The authors thank Petter Br\"{a}nd\'{e}n, Jorge Garza-Vargas, and Shouda Wang for helpful discussions related to this project. The authors thank the organizers of the Spring 2025 Brazos Analysis Seminar at Baylor University, where this project originated. We also thank the organizers of the June 2025 free probability workshop at Casa Matem\'{a}tica Oaxaca, where two of the authors had early discussions. Several related trips were possible thanks to the AMS-Simons travel grant of the second author. 

\section*{Methodology}

Various versions of ChatGPT (particularly the GPT-6 family) were used in later stages of this project for literature search and brainstorming.
\begin{itemize}
    \item The material in \cref{sec:SumFormula} and \cref{sec:ProductFormula} leading to the proofs of \cref{thmp:TransposeSum} and \cref{thmp:TransposeMult} was essentially completed in 2025 with no involvement of AI tools. Some proofs were simplified using suggestions from LLMs while writing the paper, but the results and strategies for reaching them are unchanged from 2025. The $2$-permanent formulas and their derivations from the coefficient formulas (including \cref{lem:GeneralizedEwensSum}) originated in LLM interactions, including some of the ones described below.
    \item In \cref{sec:Stability} and \cref{sec:RealRootedness}, LLMs were indispensable for discovering the connection between our real-rootedness problem and the $2$-permanent, for adapting the existing literature on permanents to $2$-permanents, and for ultimately suggesting the successful strategy for establishing real stability of \cref{thm:PermanentStable.intro}.
    \item In \cref{sec:Convergence}, LLMs help with literature search (for the logarithmic Sobolev inequality) and working out examples.  \cref{rem:rank-one-zeros}, and \cref{prop:circle} were obtained with GPT-6.3. 
\end{itemize}
While writing the paper, GPT-6.3 was used to check for technical errors, typos, and inconsistencies in notation. The paper itself was written in the traditional way, without including LLM output.

\bibliographystyle{amsplain}
\bibliography{references}

@article {AP18,
    author = {Arizmendi, Octavio and Perales, Daniel},
    title = {Cumulants for finite free convolution},
    journal = {J. Combin. Theory Ser. A},
    volume = {155},
    year = {2018},
    pages = {244--266}
}

@article {AGP23,
    author = {Arizmendi, Octavio and Garza-Vargas, Jorge and Perales, Daniel},
    title = {Finite free cumulants: multiplicative convolutions, genus expansion and infinitesimal distributions},
    journal = {Trans. Amer. Math. Soc.},
    volume = {376},
    year = {2023},
    number = {6},
    pages = {4383--4420}
}

@article {BB09,
    author = {Borcea, Julius and Br\"and\'en, Petter},
    title = {The {L}ee-{Y}ang and {P}\'olya-{S}chur programs. {I}. {L}inear operators preserving stability},
    journal = {Invent. Math.},
    volume = {177},
    year = {2009},
    number = {3},
    pages = {541--569}
}

@article{BB10,
    author = {Borcea, J. and Br\"and\'en, P.},
    journal = {Proc. Lond. Math. Soc. (3)},
    number = {1},
    pages = {73--104},
    title = {Multivariate {P}\'{o}lya-{S}chur classification problems in the {W}eyl algebra},
    volume = {101},
    year = {2010}
}

@article{branden2011iterated,
  title={Iterated sequences and the geometry of zeros},
  author={Br{\"a}nd{\'e}n, Petter},
  journal={Journal f{\"u}r die Reine und Angewandte Mathematik},
  volume={658},
  pages={115--131},
  year={2011}
}

@misc {C22,
    author = {Campbell, Jacob},
    title = {Commutators in finite free probability, {I}},
    year = {2022},
    note = {arXiv:2209.00523 [math.CO]}
}

@article{CMP,
	author = {Campbell, Jacob and Morales, Rafael and Perales, Daniel},
	doi = {10.3842/SIGMA.2025.108},
	journal = {SIGMA. Symmetry, Integrability and Geometry: Methods and Applications},
	note = {33 pages},
	pages = {108},
	title = {Even hypergeometric polynomials and finite free commutators},
	url = {https://sigma-journal.com/2025/108/},
	volume = {21},
	year = {2025}}

@book {CST-book,
    author = {Ceccherini-Silberstein, Tullio and Scarabotti, Fabio and Tolli, Filippo},
    title = {Representation theory of the symmetric groups},
    series = {Cambridge Studies in Advanced Mathematics},
    volume = {121},
    publisher = {Cambridge University Press, Cambridge},
    year = {2010}
}

@article {C03,
    author = {Collins, Beno\^{i}t},
    title = {Moments and cumulants of polynomial random variables on unitary groups, the {I}tzykson-{Z}uber integral, and free probability},
    journal = {Int. Math. Res. Not.},
    year = {2003},
    number = {17},
    pages = {953--982}
}

@article {CS06,
    author = {Collins, Beno\^{i}t and \'{S}niady, Piotr},
    title = {Integration with respect to the {H}aar measure on unitary, orthogonal and symplectic group},
    journal = {Comm. Math. Phys.},
    volume = {264},
    year = {2006},
    number = {3},
    pages = {773--795}
}

@book {HJ-book,
    author = {Horn, Roger A. and Johnson, Charles R.},
    title = {Matrix analysis},
    edition = {Second},
    publisher = {Cambridge University Press, Cambridge},
    year = {2013}
}

@book{Macdonald-book,
    author = {Macdonald, I. G.},
    edition = {Second},
    publisher = {The Clarendon Press, Oxford University Press, New York},
    series = {Oxford Mathematical Monographs},
    title = {Symmetric functions and {H}all polynomials},
    year = {1995}
}

@article {MSS22,
    author = {Marcus, Adam W. and Spielman, Daniel A. and Srivastava, Nikhil},
    title = {Finite free convolutions of polynomials},
    journal = {Probab. Theory Related Fields},
    volume = {182},
    year = {2022},
    number = {3-4},
    pages = {807--848}
}

@misc {M21,
    author = {Marcus, Adam},
    title = {Polynomial convolutions and (finite) free probability},
    year = {2021},
    note = {arXiv:2108.07054 [math.CO]}
}

@book{Mar49,
  title={Geometry of polynomials},
  author={Marden, Morris},
  number={3},
  year={1949},
  publisher={American Mathematical Soc.}
}

@book {Meckes-book,
    author = {Meckes, Elizabeth S.},
    title = {The random matrix theory of the classical compact groups},
    series = {Cambridge Tracts in Mathematics},
    volume = {218},
    publisher = {Cambridge University Press, Cambridge},
    year = {2019}
}

@article {MP16,
    author = {Mingo, James A. and Popa, Mihai},
    title = {Freeness and the transposes of unitarily invariant random matrices},
    journal = {J. Funct. Anal.},
    volume = {271},
    year = {2016},
    number = {4},
    pages = {883--921}
}

@book {NS-book,
    author = {Nica, Alexandru and Speicher, Roland},
    title = {Lectures on the combinatorics of free probability},
    series = {London Mathematical Society Lecture Note Series},
    volume = {335},
    publisher = {Cambridge University Press, Cambridge},
    year = {2006}
}

@article {S22,
    author = {Szeg\"{o}, G.},
    title = {Bemerkungen zu einem {S}atz von {J}. {H}. {G}race \"{u}ber die
              {W}urzeln algebraischer {G}leichungen},
    journal = {Math. Z.},
    volume = {13},
    year = {1922},
    number = {1},
    pages = {28--55}
}

@article {V88,
    author = {Vere-Jones, D.},
    title = {A generalization of permanents and determinants},
    journal = {Linear Algebra Appl.},
    volume = {111},
    year = {1988},
    pages = {119--124}
}

@article {W22,
    author = {Walsh, J. L.},
    title = {On the location of the roots of certain types of polynomials},
    journal = {Trans. Amer. Math. Soc.},
    volume = {24},
    year = {1922},
    number = {3},
    pages = {163--180}
}

@book {Billingsley-book,
    author = {Billingsley, Patrick},
    title = {Convergence of probability measures},
    edition = {Second},
    series = {Wiley Series in Probability and Statistics},
    publisher = {John Wiley \& Sons, New York},
    year = {1999},
    doi = {10.1002/9780470316962}
}

@article {H69,
    author = {Halmos, Paul R.},
    title = {Two subspaces},
    journal = {Trans. Amer. Math. Soc.},
    volume = {144},
    pages = {381--389},
    year = {1969},
    doi = {10.1090/S0002-9947-1969-0251519-5}
}

@article {HW53,
    author = {Hoffman, Alan J. and Wielandt, Helmut W.},
    title = {The variation of the spectrum of a normal matrix},
    journal = {Duke Math. J.},
    volume = {20},
    number = {1},
    pages = {37--39},
    year = {1953},
    doi = {10.1215/S0012-7094-53-02004-3}
}

@misc {K21,
    author = {K{\"o}stenberger, Georg},
    title = {{W}eingarten calculus},
    year = {2021},
    note = {\href{https://arxiv.org/abs/2101.00921v2}{arXiv:2101.00921v2}}
}

@book {Ledoux-book,
    author = {Ledoux, Michel},
    title = {The concentration of measure phenomenon},
    series = {Mathematical Surveys and Monographs},
    volume = {89},
    publisher = {American Mathematical Society, Providence, RI},
    year = {2001},
    doi = {10.1090/surv/089}
}

@article {MM13,
    author = {Meckes, Elizabeth S. and Meckes, Mark W.},
    title = {Spectral measures of powers of random matrices},
    journal = {Electron. Commun. Probab.},
    volume = {18},
    number = {78},
    pages = {1--13},
    year = {2013},
    doi = {10.1214/ECP.v18-2551}
}

@book {Rudin-book,
    author = {Rudin, Walter},
    title = {Principles of mathematical analysis},
    edition = {Third},
    publisher = {McGraw-Hill, New York},
    year = {1976}
}

@book {SS-book,
    author = {Stein, Elias M. and Shakarchi, Rami},
    title = {Complex analysis},
    series = {Princeton Lectures in Analysis},
    volume = {II},
    publisher = {Princeton University Press, Princeton, NJ},
    year = {2003}
}

@article{Wagner2011,
  author  = {Wagner, David G.},
  title   = {Multivariate stable polynomials: theory and applications},
  journal = {Bulletin of the American Mathematical Society},
  volume  = {48},
  number  = {1},
  pages   = {53--84},
  year    = {2011},
}

@book {VDN,
    author = {Voiculescu, D. V. and Dykema, K. J. and Nica, A.},
    title = {Free random variables},
    series = {CRM Monograph Series},
    volume = {1},
    publisher = {American Mathematical Society, Providence, RI},
    year = {1992}
}

@book {Gould,
    author = {Gould, Henry W.},
    title = {Combinatorial identities},
    publisher = {Henry W. Gould, Morgantown, WV},
    year = {1972}
}

\end{document}